\documentclass{amsart} 

\usepackage{xcolor}

\usepackage{lmodern}
\usepackage{babel}
\usepackage{amssymb, latexsym, amsmath, amsfonts, hyperref, enumerate,  fancyhdr}
\usepackage{amsmath,amscd}
\usepackage{cleveref}
\usepackage{mathrsfs}
\usepackage{mathtools}
\usepackage{a4wide}

\usepackage[english=usenglishmax]{hyphsubst}
\usepackage{microtype}

\renewcommand{\leq}{\leqslant}
\renewcommand{\geq}{\geqslant}

	\title[]{A noncommutative Ionescu-Wainger multiplier theorem}
	
	

\author{Guixiang Hong}
\author{\'Eric Ricard}

\address{Institute for Advanced Study in Mathematics, Harbin Institute of Technology, Harbin 150001, China.}
\email{gxhong@hit.edu.cn}
\address{UNICAEN, CNRS, LMNO, 14000 Caen, France}
\email{eric.ricard@unicaen.fr}

\theoremstyle{plain}
\newtheorem{thm}{Theorem}[section]

\newtheorem{lem}[thm]{Lemma}

\newtheorem{prop}[thm]{Proposition}

\theoremstyle{definition}
\newtheorem{defn}[thm]{Definition}

\newtheorem{rem}[thm]{Remark}

\begin{document}

\begin{abstract}
By establishing acceptable $L_p$ bounds for Fourier multipliers with symbols localized to major arcs, the Ionescu-Wainger multiplier theorem has become an indispensable tool in discrete Fourier
analysis. In the present paper, motivated by a program on noncommutative discrete harmonic analysis and its applications to noncommutative ergodic theory, we establish a matrix-valued (or more generally a von Neumann algebra-valued) Ionescu-Wainger multiplier theorem. On the other hand, we show the failure of the signed Ionescu–Wainger multiplier estimate by constructing a counterexample. This reveals new phenomena in the noncommutative setting, {}{which is related to the long-standing study of} the correct formulation of noncommutative square functions.

\end{abstract}

\maketitle


\section{Introduction}
{}{In the classical setting,} Bourgain's series of works \cite{Bou881, Bou882, Bou89} on ergodic theorem along arithmetic sets has {}{inaugurated} a new {}{research direction} called discrete Fourier analysis. Indeed, Stein and Wainger \cite{StWa90} put Bourgain's result into the framework of discrete Radon transform and obtained the $L_p$-boundedness for $p$ close to 2; see \cite[Section II.1.1]{FITWetal20} for Stein's fundamental contribution in discrete Fourier analysis. The main breakthrough was made then in \cite{IoWa05}, where the authors established acceptable $L_p$-bounds for Fourier multipliers with symbols localized to major arcs, called the Ionescu-Wainger multiplier or sampling theorem. With this new tool, discrete Fourier analysis has made substantial progress in the last twenty years and found significant applications to ergodic theory; see the ICM 2026 survey by Mirek  \cite{Mir26}  and the references therein for more information.

Motivated by noncommutative martingale and ergodic inequalities as well as noncommutative harmonic analysis (cf. e.g. the survey paper \cite{HWX26} and the references therein), the authors have built a noncommutative theory of Bourgain's seminal results through a series of works \cite{CHW, HW, HLRW}, improving greatly previous results \cite{JuXu07, HLW21, HRW23}. Then it is natural to ask for noncommutative analogues of the theory of discrete Fourier analysis as well as its applications to Furstenberg's type ergodic theory for von Neumann algebras {}{that was initiated} in \cite{AET11}; the latter classical theory {}{has been thoroughly reviewed} in the ICM survey \cite{Mir26}. The most challenging obstacle to this ambitious project is the existence of a noncommutative analogue of the Ionescu-Wainger's multiplier theorem.

The original Ionescu-Wainger multiplier theorem \cite[Theorem 1.5]{IoWa05} has been greatly extended by Tao \cite{Tao21} {}{with an improved constant;} see \cite{KMPWW26} for a further generalization on canonical fractions. {}{Following \cite{Tao21}, we establish} a noncommutative analogue of Ionescu-Wainger sampling theorem for generalized major arc sets. 

\bigskip

{}{To clarify the motivation} and state the main result, {}{we use the notation} introduced in \cite{Tao21}.
Given a smooth symbol $m \in C_c^\infty(\mathbb{R}^d)$, the associated
Fourier multiplier operator on $L_2(\mathbb{R}^d)$ is denoted by $T_m$, while the Fourier multiplier operators
 on $\ell_2(\mathbb{Z}^d)$ for various shifts
$\alpha \in \mathbb{T}^d$ is denoted by $T_{m;\alpha}$ given by the formula $T_{m;\alpha} := T_{m_\alpha}$
where $m_\alpha \in C^\infty(\mathbb{T}^d)$ is the symbol
\[
m_\alpha(\xi)
:=
\sum_{\theta \in \mathbb{R}^d:
\, \xi = \alpha+\theta \!\!\!\!\pmod{\mathbb{Z}^d}}
m(\theta).
\]
Equivalently, one has
\[
T_{m;\alpha}f(n)
=
\int_{\mathbb{R}^d}
m(\theta)
e^{-2i\pi n \cdot (\alpha+\theta)}
\widehat{f}_{\mathbb{Z}^d}(\alpha+\theta)
\, d\theta.
\]
More generally, for any finite set
$\Sigma \subset \mathbb{T}^d$, define
\[
T_{m;\Sigma}
:=
\sum_{\alpha \in \Sigma} T_{m;\alpha}.
\]

If the support of $m$ is suitably restricted, then the
$\ell_p(\mathbb{Z}^d)$ multiplier theory of $T_{m;\alpha}$
or $T_{m;\Sigma}$ is closely related to the
$L_p(\mathbb{R}^d)$ multiplier theory of $T_m$. For instance, the classical sampling theorem is stated as: If $m \in C_c^\infty(\mathbb{R}^d)$ is supported in
$[-\tfrac12,\tfrac12]^d$, then
\begin{align}\label{classical}
\|T_{m;0}\|_{B(\ell_p(\mathbb{Z}^d;X))}
\leq
O(1)^d
\|T_m\|_{B(L_p(\mathbb{R}^d;X))},
\end{align}
for any $d \geq 1$,
$1 \leq p \leq \infty$, and any Banach space $X$. A {}{more subtle} sampling result originates from Bourgain's papers \cite{Bou881, Bou882}, and was explicitly formulated in  \cite{MSW02} (see Lemma \ref{lem:MSW}), which is {}{now called} Magyar-Stein-Wainger's sampling theorem. This theorem says that the above inequality \eqref{classical} also holds for $T_{m;\mathbb{T}^d[Q]}$ and $m \in C_c^\infty(\mathbb{R}^d)$ supported in
$[-\tfrac1{2Q},\tfrac1{2Q}]^d$, where $Q$ is any positive integer and 
\[
\mathbb{T}^d[Q]
:=
\{x \in \mathbb{T}^d : Qx = 0\}
=
\left(
\frac{1}{Q}\mathbb{Z}/\mathbb{Z}
\right)^d,
\]
a finite subgroup of $\mathbb{T}^d$.

For any $\xi_0 \in \mathbb{R}^d$, let
$\xi_0 + [-r,r]^d$
denote the closed cube of {}{side length} $2r$ centred at $\xi_0$.
We also define analogous balls (or cubes or ``arcs'')
$\alpha + [-r,r]^d \subset \mathbb{T}^d$
for $\alpha \in \mathbb{T}^d$.
The Magyar-Stein-Wainger's sampling theorem enables us to control certain Fourier multiplier operators whose
symbol is supported in sets of the form $\mathbb{T}^d[Q]+[-\varepsilon,\varepsilon]^d$ for $0<\varepsilon<\frac1{2Q}$. For applications to discrete harmonic analysis (particularly involving averaging over {}{\textquotedblleft}arithmetic{}{\textquotedblright} sets such as polynomial
sequences or primes), {}{it would be desirable to have} a similar estimate that could handle symbols supported on the {}{\textquotedblleft}classical major arcs{}{\textquotedblright}
\begin{align}\label{classical major arc}
\bigcup_{q=1}^N\mathbb{T}^d[q]+[-\varepsilon,\varepsilon]^d
\end{align}
for some $N \geq 1$ and $\varepsilon> 0$ small enough. It turns out that these classical arcs are
inconvenient to work with directly for $\ell_p$-multiplier theory. However, in the remarkable work of Ionescu and Wainger \cite{IoWa05},
a more complicated major arc set 
$$\mathfrak{M}=\Sigma_{\leq k} +[-\varepsilon, \varepsilon]^d$$
was introduced which (for suitable choices of parameters) contained the
classical major arc set \eqref{classical major arc} while simultaneously enjoying a satisfactory $\ell_p$-multiplier theory for relatively large values of $\varepsilon$. The Ionescu–Wainger multiplier theorem {}{has since become indispensable} in many results in discrete harmonic analysis, in particular providing an analogue of Littlewood-Paley theory adapted to major arcs; see e.g., \cite{ISMW07, MST17, MST19, MSZ20, KMT22}

In \cite{Tao21}, Tao greatly improved  the Ionescu–Wainger theorem by not only introducing more general major arc sets but also quantifying the dependence on various parameters. The following definition was taken from \cite[Definition 1.3]{Tao21}.

\begin{defn}\label{def:major arc system}
A major arc parameter set is a quadruplet $(d,k,S,\varepsilon)$ where
$d,k \geq 1$ are integers, $S$ is a finite collection of pairwise coprime
integers, and $\varepsilon > 0$ is a real number.
For any $A \subseteq S$, we let $Q_A$ denote the positive integer
$
Q_A := \prod_{q \in A} q
$
(with the usual convention $Q_{\emptyset}=1$), and define the subgroup
\[
\Sigma_{\subseteq A} := \mathbb{T}^d[Q_A].
\]
We then let $\Sigma_A$ denote the set
\[
\Sigma_A := \Sigma_{\subseteq A}
\setminus
\bigcup_{B \subsetneq A} \Sigma_{\subseteq B}.
\]
Thus for instance
$
\Sigma_{\emptyset}
=
\Sigma_{\subseteq \emptyset}
=
\mathbb{T}^d[1]
=
\{0\}.
$
We define the sets
\[
\binom{S}{k}
:=
\{A \subseteq S : |A| = k\},\;
\binom{S}{\leq k}
:=
\{A \subseteq S : 0 \leq |A| \leq k\}
\]
and then
\[
\Sigma_{\leq k}
:=
\bigcup_{A \in \binom{S}{\leq k}}
\Sigma_{\subseteq A}
=
\bigcup_{A \in \binom{S}{\leq k}}
\Sigma_A.
\]
The major arc set
$
\mathfrak{M} = \mathfrak{M}(d,k,S,\varepsilon)
$
associated to the parameter set $(d,k,S,\varepsilon)$ is defined as
\[
\mathfrak{M}
:=
\Sigma_{\leq k}
+
[-\varepsilon,\varepsilon]^d.
\]
A major arc parameter set is said to be $(r,c)$-good for some integer
$r \geq 1$ and $0<c<1$ if one has the smallness condition
\begin{align}\label{small varepsilon}
\varepsilon<\frac{c}{2r q_{\max}^{2rk}}
\end{align}
for some integer $q_{\max}$ that is greater than or equal to all the
elements of $S$.
\end{defn}

Given a noncommutative measure space $\mathcal M=(\mathcal M,\tau)$, denote $\mathcal A$ be the tensor algebra $\ell_\infty(\mathbb Z^d)\overline{\otimes}\mathcal M$ equipped with the tensor trace. The resulting noncommutative $L_p$-spaces share many similar properties as classical Lebesgue spaces. A linear map $T$ defined on $L_p$ is called completely bounded if the {}{matrix amplification} $id_{n}\otimes T$ is bounded on $S^n_p\otimes L_p$ for all $n$, where $id_n=id_{M_n(\mathbb C)}$ denotes the identity map on $n$-dimensional matrix algebra and $S_p^n$ is the resulting Schatten class. One can find these {}{fundamental notions} in any standard reference such as \cite{PiXu03}.

The noncommutative analogue of Ionescu-Wainger sampling theorem is stated as follows:

\begin{thm}\label{thm:nc Ionescu-Wainger sampling}
Let $(d,k, S,\varepsilon)$ be a major arc parameter set which is $(r,c)$-good for some $r\in \mathbb N_+$ and $0<c<1$. Let $m\in C_c^\infty(\mathbb R^d)$ be supported on $[-\varepsilon,\varepsilon]^d$.  If $T_m$ is completely bounded on $L_{2r}(\mathbb R^d)$, then $T_{m;\Sigma_{\leq k}}$ is also completely bounded on $\ell_{2r}(\mathbb Z^d)$; moreover, for any given noncommutative measure space $\mathcal M=(\mathcal M,\tau)$,
\begin{align}\label{nc Ionescu-Wainger sampling}
\|T_{m;\Sigma_{\leq k}}\|_{B(\ell_{2r}(\mathbb Z^d; L_{2r}(\mathcal M)))}\leq O_c(1)^d \, O(r)^{2k}\|T_{m}\|_{CB(L_{2r}(\mathbb R^d;L_{2r}(\mathcal M)))}.
\end{align}
\end{thm}

The Hilbert-valued result \cite[Theorem 1.4]{Tao21} appears to be a special case of Theorem \ref{thm:nc Ionescu-Wainger sampling}  as one can view the Hilbert space $H$ as a complemented subspace of the matrix algebra $H^c\subset S_p(H)$ for any $0<p\leq\infty$.  Note that the constant $O(r)^{2k}$ in \eqref{nc Ionescu-Wainger sampling} is different from  ${O\bigl(r \mathrm{Log}^{1/2}(k)\bigr)^k}$ for the scalar (or Hilbert)-valued functions in \cite[Theorem 1.4]{Tao21},  which suggests the requirement of new approach to the above noncommutative sampling theorem. 
By tracing the constants in Tao's argument \cite{Tao21}, 
if the linear sunflower conjecture were solved (cf. \cite[Section 3]{Tao21}), then $\mathrm{Log}(k)$ reduces to 1 and the classical bound may be sharpened to be $O(r)^{k}$, but it would be still unclear to have a noncommutative analogue.

Define an {\it operator-valued major arc system} adapted to a $(r,c)$-good $(d,k, S,\varepsilon)$ to be a collection $(f_\alpha)_{\alpha\in\Sigma_{\leq k}}$ of $f_\alpha\in \ell_{2r}(\mathbb Z^d; L_{2r}(\mathcal M))$ with Fourier support in $\alpha+[-\varepsilon,\varepsilon]^d$ for each $\alpha\in \Sigma_{\leq k}$. For $\Sigma\subseteq \Sigma_{\leq k}$, we define
$$f_{\Sigma}:=\sum_{\alpha\in\Sigma}f_\alpha.$$

Theorem  \ref{thm:nc Ionescu-Wainger sampling} will follow in a similar way as in \cite{Tao21} from a description of the $L_{2r}$-norm of the sum $f_{\Sigma_{\leq k}}$---\eqref{square function inequalities} and a companion result---\eqref{Rubio de Francia estimate} appearing in Theorem \ref{thm:square function inequalities} below. This passage will be given in Section \ref{proof Theorem 1.2}.
Theorem \ref{thm:square function inequalities} is a noncommutative version of Theorem 4.3 of \cite{Tao21}, but the expression seems quite different. Actually, it had taken a while for us to identify the correct expression \eqref{square function inequalities}, which  plays the role of $L_{2r}$-norm of the classical square function.

\begin{thm}\label{thm:square function inequalities}
 Let $\mathcal M=(\mathcal M, \tau)$ be a noncommutative measure space. Let $(d,k, S,\varepsilon)$ be a major arc parameter set which is $(r,c)$-good for some integer $r\geq1$ and $0<c<1$. 
 
{\rm (i)} If $(f_\alpha)_{\alpha\in\Sigma_{\leq k}}$ is an operator-valued major arc system adapted to $(d,k, S,\varepsilon)$, then one has
 \begin{align}\label{square function inequalities}
 \nonumber& O(r)^{-4rk}\|f_{\Sigma_{\leq k}}\|^{2r}_{L_{2r}(\mathcal A)}\\
&\quad\quad\leq \sum_{A\in \binom{S}{\leq k}}\left\|\sum_{\begin{array}{c} {B\in \binom{S\setminus A}{\leq k-|A|}, \beta\in \Sigma_B} \\ {C\in \binom{S\setminus (A\cup B)} { \leq k-|A|-|B|}, \gamma\in \Sigma_C} \end{array}}f_{\beta+\gamma+\Sigma_A}\otimes e_{\beta, \gamma}\right\|^{2r}_{L_{2r}(\mathcal A\overline{\otimes}B(\ell_2))}\\
\nonumber&\quad\quad\leq  O_{c}(1)^{2rd}O(1)^{2rk}\|f_{\Sigma_{\leq k}}\|^{2r}_{L_{2r}(\mathcal A)}.
 \end{align} 
Here and below, $e_{\beta,\gamma}$ is the canonical
matrix units.

{\rm (ii)} Let $\varphi_0\in C_c^\infty(\mathbb R)$ be a bump function supported on $[-1,1]$, and $\varphi\in C_c^\infty(\mathbb R^d)$ be the symbol 
 $$\varphi(\xi_1,\dotsm,\xi_d)=\prod^d_{j=1}\varphi_0(\frac{\xi_j}{\varepsilon}).$$
 Then for any $2\leq p\leq\infty$ and $f\in L_p(\mathcal A)$, we have
  \begin{align}\label{Rubio de Francia estimate}
\nonumber&\sum_{{A\in \binom{S} { \leq k} }}\left\|\sum_{\begin{array}{c} {B\in \binom{S\setminus A}{ \leq k-|A|}, \beta\in \Sigma_B} \\ {C\in \binom{S\setminus (A\cup B)} { \leq k-|A|-|B|}, \gamma\in \Sigma_C} \end{array}}(T_{\varphi;\beta+\gamma+\Sigma_A}f)\otimes e_{\beta,\gamma}\right\|^{p}_{L_p(\mathcal A\overline{\otimes}B(\ell_2))}\\
&\quad\quad\leq O_{\varphi_0}(1)^{pd}O(1)^{pk}\|f\|^p_{L_{p}(\mathcal A)}.
 \end{align} 
\end{thm}

{}{The presence of the Schatten class} in \eqref{square function inequalities}, {}{which does not have the so-called property} ($\alpha$) (see e.g. \cite{Pis98}), forbids a full generalization of \cite[Theorem 1.4]{Tao21}, i.e., the Fourier multipliers 
$$\sum_{A\in \binom{S} {\leq k} }\varepsilon_AT_{m;\Sigma_A}$$
{}{are not uniformly bounded on} $\ell_{2r}(\mathbb Z^d; L_{2r}(\mathcal M))$ {}{with respect to} arbitrary choice $\varepsilon_A\in \{-1,1\}$ and $(\mathcal M,\tau)$. See a counterexample constructed in the last section.

As in the commutative case, Theorem \ref{thm:square function inequalities} will be deduced from the orthogonality properties of major arc system $(f_\alpha)_{\alpha\in\Sigma_{\leq k}}$; see \cite[Lemma 4.2]{Tao21}. But it is this deduction that presents significant obstacles and requires entirely new ideas because of the noncommutativity. Actually, 
the requirement of substantial new approaches to the exploitation of the orthogonality in the noncommutative setting have manifested in showing the noncommutative Khintchine inequalities \cite{Lus86, LuPi91, PiRi17} and the noncommutative Burkholder-Gundy inequalities \cite{PiXu97} etc.. These square function type estimates, together with noncommutative maximal inequalities \cite{Pis98, Jun02, JuXu07, Mei07}, {}{constitute the cornerstone} results of the theory of noncommutative analysis; without them, there would have been no development of noncommutative analysis. One can find more information in the survey paper \cite{HWX26}.

Below, let us explain in the present specific noncommutative situation the difficulties appearing and the new idea required by reviewing Tao's strategy in showing his \cite[Theorem 4.3 (i)]{Tao21} (see also Pages 6-7 of the cited paper). 

\smallskip

(i) First, he introduced the notion of Type II $2r$-superorthogonal hypersystems following the terminology firstly appeared in \cite{Pie21} and exploited the so-called {\it denominator orthogonality} to show that the scalar-valued hypersystem $(f_{A})_{A\in \binom{S}{\leq k}}$ is Type II $2r$-superorthogonal (cf. \cite[Lemma 4.2 (ii)]{Tao21}), and established an upper Khintchine type inequality for the hypersystems by starting with the system case $k=1$ (cf. \cite[Theorem 2.3(ii)]{Tao21}).   

In the noncommutative setting,  the notion of Type II $2r$-superorthogonal hypersystems can be formulated word for word, and the operator-valued system $(f_{A})_{A\in \binom{S}{\leq k}}$ is again Type II $2r$-superorthogonal that can be deduced from the denominator orthogonality in the same way. The difficult appears in showing the Khintchine type inequality for the system. Various classical approaches (cf. \cite{IoWa05, MSZ20, Pie21, Tao21}) to handling the expansion of $\|\sum_sf_s\|^{2r}_{2r}$ are quite elementary but highly points-dependent, such as triangle inequality for scalars, the convexity of power functions, that the order of the product of scalars can be arbitrarily exchanged and the product of positive scalars remains positive,   all of which are impossible to have noncommutative analogues.

To overcome this obstacle, we explore the symmetric structure implicitly behind the expansion by using the combinatorial theory involving M\"obius inversion (cf. \eqref{inversion}) and obtain the desired estimate \eqref{Pisier's est} via a probabilistic representation \eqref{Psi}. This idea has its source of inpiration from Pisier's work \cite{Pis00}, and was independently found in a recent work \cite[Section 4]{HLRW}. See Section \ref{upper Khintchine} for more details.

Based on the result in the case $k=1$---Theorem \ref{thm:Khintchin inequality}, as in \cite{Tao21}, the authors have also obtained the Khintchine type inequalities for hypersystems in another work \cite{HoRi} by using the
probabilistic decoupling trick. But this cannot be used in the similar way as that in Tao's strategy, which is closely related to the next comment. 

\smallskip

(ii) Second, Tao exploited a {}{\textquotedblleft}nonconcentration estimate{}{\textquotedblright} to estimate this square
function norm of hypersystems by an expression summing over various {}{\textquotedblleft}sunflowers{}{\textquotedblright} in $S$. This was achieved through a probabilistic Erd\"os-Rado theorem established by Tao \cite[Lemma 3.1]{Tao21}.
This approach seems extremely challenging to have a noncommutative extension since to apply probabilistic Erd\"os-Rado theorem, the integrand had to be regarded as a probability density
function in Tao's argument (cf. \cite[Corollary 3.2]{Tao21}). 

On the other hand, in the case $k=1$, the nonconcentration inequality had already been  established in \cite[Lemma 2.3]{IoWa05} or \cite[Lemma 4.1]{Pie21} through more elementary approaches. But these approaches are again highly points-dependent, and do not admit noncommutative extensions.

Instead, for the system $k=1$, we observe that with more effort such as boostraping and interpolation the combinatorial approach involving M\"obius inversion developed above may be explored to obtain a noncommutative version of the nonconcentration inequality. See the proof of Theorem \ref{thm:non-concentration} for more details.

\smallskip

(iii) Now in the case $k=1$, one first applies the denominator orthogonality and the upper Khintchine type inequality to obtain an upper square function for the major arc systems in \eqref{s1}, and then uses the nonconcentration inequality to have \eqref{s2}. The first term of \eqref{s2} is already of the form appearing in the expression \eqref{square function inequalities}. For the second term, two more crucial ingredients are required to turn it into the form \eqref{square function inequalities}.

The first one is the identity \eqref{numerator orth k=1} that follows from the {\it numerator orthogonality}. It is worthy to mention that 
this way of using numerator orthogonality was first observed by Tao in \cite[Lemma 4.2 (iii)]{Tao21}, which is particularly useful in the noncommutative setting, since the original way \cite{IoWa05} (see \cite{MSZ20} for a slightly improved version) was through a multi-linear Khintchine type {\it inequality} that fails in our setting. The reason behind is because the multiplication of positive operators might not be  positive.

The second ingredient is an inequality like \eqref{01}. This inequality is obvious in the commutative case but is highly nontrivial for operators since again the multiplication of positive operators might not be even self-adjoint. To exploit the symmetric structure behind, we explore again the combinatorial machine mentioned above. But we still do not know whether the constant can be improved to be 1.

\smallskip

(iv) For the cases $k\geq2$, as mentioned in (ii), it seems impossible to proceed as in Tao's paper \cite{Tao21} since we have no idea on how to apply the sunflower bound. Moreover, a try on iterating the noncommutative nonconcentration inequality \eqref{01} fails either.

Instead, we exploit the probabilistic decoupling method to directly handle \eqref{square function inequality k}. Here, the most difficult and  highly nontrivial point is to formulate the desired estimate \eqref{square function inequality k}. The essential ingredient is the two partial isometries $P, Q$ defined in \eqref{isometry P} and \eqref{isometry Q} respectively. They will link the norm of iterated noncommutative square functions with the desired expression \eqref{square function inequalities} in \eqref{dominate mix-norm}, and reduces \eqref{square function inequality k} to the iteration of square function inequalities \eqref{square function inequality for a partition} and the result in the case $k=1$. During the arguments, the above-mentioned denominator/numerator orthogonality have to be treated more carefully. 

\smallskip

(v) The above steps complete the proof of the first inequality in Theroem \ref{thm:square function inequalities}(i). The second inequality will be an easy consequence of Theorem \ref{thm:square function inequalities}(ii); see Section \ref{proof of lower square function}. Now the subtle point lies at the Rubio de Francia type square function inequality \eqref{Rubio de Francia estimate}. As pointed out in (iv), the quantity on the left hand side of this inequality should be viewed a consequence of iteration. On the other hand, it is a kind of similar iteration that yields the failure of $(L_\infty, BMO)$-estimate of operator-valued Rubio de Francia square function for arbitrary families of disjoint intervals, and it is this failure that makes it become an open problem circulated in the noncommutative analysis community (cf. \cite[Page 731]{Par26}.

However, for the present estimate \eqref{Rubio de Francia estimate}, by carefully modifying Tao's argument via introducing Lemma \ref{lem:delta separated}, we are finally able to verify  its validity. The reason behind is that \eqref{Rubio de Francia estimate} could be understood as iteration of Rubio de Francia square function inequalities with respect to equal-length intervals.

\bigskip

\noindent{\bf Note.} A rough manuscript of the present paper was completed on February 2026 shortly after the first author's visit at Caen in 2025, and was presented in the meeting {}{\textquotedblleft}Harmonic analysis and von Neumann algebras{}{\textquotedblright} at ICMAT on May 2026. Almost in the same time, Wenbo Li has started investigating on vector-valued continous Radon transform and also made important progress on its discrete analogue. Exploiting the noncommutative Ionescu-Wainger multiplier theorem established in the paper, Wenbo Li, Liang Wang and the authors of the present paper have been able to obtain complete noncommutative analogues of the fundamental results in \cite{IoWa05, ISMW07} among other others. Further applications of the noncommutative multiplier theorem, such as applications to noncommutative ergodic theory have been under progress.




\section{Some preparatory results}
In this section, we shall present the combinatoric approach to getting around the challenging difficulties caused by the numerous use of pointwise arguments in commutative analysis. We fix a noncommutative measure space $\mathcal M=(\mathcal M,\tau)$ in the present section, and apply these preparatory results to $\mathcal M=\mathcal A$ or $\mathcal A\overline{\otimes}B(\ell_2)$ in later sections where $\mathcal A$ is the algebra of essential bounded function defined on $\mathbb Z^d$ but taking values in another von Neumann algebra.

\subsection{Related combinatorial theory}\label{combinatoric}
The well known ideas from the combinatorial theory of partitions to be used below can be found, for instance, in Rota's texts \cite{Rot, Rot64} or in the book \cite{And84}. Denote by $P_n$ the lattice of all partitions of $[1,\dotsm, n]$, equipped with
the following order: we write $\sigma \leq\pi$ (or equivalently $\pi\geq \sigma$) when every {\it block}
of the partition $\sigma$ is contained in some block of $\mu$. Let $\dot{0}$ and $\dot{1}$ be respectively the
minimal and maximal elements in $P_n$, so that $\dot{0}$ is the partition into $n$ singletons and
$\dot{1}$ the partition formed of the single set $\{1,\dotsm, n\}$. 

We denote by $\nu(\pi)$ the number of
blocks of $\pi$ so that $\nu(\dot 0)=n$ and $\nu(\pi)=1$. For any $\pi\in P_n$ and any $i=1,\dotsm,n$, we denote by $r_i(\pi)$ the number of blocks
(possibly 0) of $\pi$ of cardinality $i$. It is easy to note that $\sum^n_{i=1}ir_i(\pi)=n$ and $\sum^n_{i=1}r_i(\pi)=\nu(\pi)$.

Given two partitions $\sigma,\pi$ with $\sigma\leq\pi$, $r_i(\sigma,\pi)$ is the number of blocks of $\sigma$ made up of exactly $i$ blocks of $\pi$ so that $r_i(\pi)=r_i(\dot0,\pi)$; and the M\"obius function is denoted by $\mu(\sigma,\pi)$ which has the following fundamental property.

\begin{prop}\label{prop:mobius function}
Let $V$ be a vector space. Consider two functions $\Phi:\;P_n\rightarrow V$ and $\Psi: \;P_n\rightarrow V$.

{\rm(i)} If
$$\Psi(\sigma)=\sum_{\sigma\leq\pi}\Phi(\pi),$$
then
 $$\Phi(\sigma)=\sum_{\sigma\leq\pi}\mu(\sigma,\pi)\Psi(\pi).$$
 
{\rm(ii)} If
$$\Psi(\sigma)=\sum_{\sigma\geq\pi}\Phi(\pi),$$
then
 $$\Phi(\sigma)=\sum_{\sigma\geq\pi}\mu(\sigma,\pi)\Psi(\pi).$$
 
 {\rm(iii)} In particular,
$$ \sum_{\dot0\leq\sigma\leq\pi}\mu(\sigma,\pi)=0,\quad\forall \pi\neq\dot0.$$
 
\end{prop}

We need the following estimates.

\begin{prop}\label{prop:estimates of mobius function}
For any $\sigma,\pi$ with $\sigma\leq\pi$ one has
$$\mu(\sigma,\pi)=\prod^{m}_{i=1}[(-1)^{i-1}(i-1)!]^{r_i(\sigma,\pi)}$$
where $m$ is the number of blocks of $\sigma$, and in particular,
$$\mu(\dot0,\pi)=\prod^{n}_{i=1}[(-1)^{i-1}(i-1)!]^{r_i(\pi)}.$$
Moreover, we have for $n\geq2$
\begin{align}\label{estimate of mobius function 1}
\sum_{\pi\in P_n}|\mu(\dot0,\pi)|=n!,
\end{align}

\begin{align}\label{estimate of mobius function 4}
\sum_{\dot0<\pi:r_1(\pi)=0}\sum_{\dot0<\sigma\leq\pi:r_1(\sigma)=0}|\mu(\sigma,\pi)|\leq 2^n n!.
\end{align}
\end{prop}

\begin{proof}
Identity \eqref{estimate of mobius function 1} is a standard fact following from Schtitzenberger's theorem (see e.g. \cite{And84} or \cite{Rot, Rot64}).
The only non classical fact is \eqref{estimate of mobius function 4}. The upper bound is obtained trivially by removing the conditions on $r_1(\pi)$ and $>0$. Using \eqref{estimate of mobius function 1} for the block of $\sigma$, one gets $\sum_{\dot0<\sigma\leq\pi, r_1(\sigma)=0}|\mu(\sigma,\pi)|=\sum_{\sigma, r_1(\sigma)=0} |\sigma|!\leq n!2^n$.
\end{proof}

\begin{rem}
    Taking the conditions $r_1=0$ into account, one can actually improve the bound to $\rho^n n!$ for some $0<\rho<1$ using classical tools from partition theory.
\end{rem}

We now apply these abstract results to set the framework for the questions of interest to us. Let $V_1,\dotsm, V_n, V$ be vector spaces equipped with a product multilinear form
$$\varphi: \;V_1\times \dotsm\times V_n\rightarrow V.$$
Let $S$ be a finite set. For each $k=1,2,\dotsm, n$ and $s\in S$, we consider elements $f_s(k)\in V_k$, and the sum
$$F_k=\sum_{s\in S}f_s(k).$$
Then we are interested in expanding in a specific manner the quantity
$$\varphi(F_1,\dotsm, F_n).$$
 Since it is a multilinear form, one may write
 $$\varphi(F_1,\dotsm, F_n)=\sum_g\varphi(f_{g(1)}(1),\dotsm, f_{g(n)}(n))$$
where the sum runs over all functions $g:\;[1,\dotsm, n]\rightarrow S$. Let $\pi(g)$ be the partition associated to $g$, i.e. the partition obtained from $\bigcup_{s\in S}g^{-1}(\{s\})$ after deleting all the empty blocks.
Thus one may rewrite it as
$$\varphi(F_1,\dotsm, F_n)=\sum_{\sigma\in P_n}\Phi(\sigma)$$
where 
$$\Phi(\sigma)=\sum_{g:\pi(g)=\sigma}\Phi(f_{g(1)}(1),\dotsm, f_{g(n)}(n)).$$ If let $\Psi(\sigma)=\sum_{\sigma\leq\pi}\Phi(\pi)$, one can use Proposition \ref{prop:mobius function} (i) to rewrite
\begin{align*}
\varphi(F_1,\dotsm, F_n)&=\Psi(\dot 0)=\sum_{\dot0\leq\sigma}\Phi(\sigma)\\
&=\sum_{\dot0\leq\sigma:r_1(\sigma)\geq1}\Phi(\sigma)+\sum_{\dot0\leq\sigma:r_1(\sigma)=0}\Phi(\sigma)\\
&=\sum_{\dot0\leq\sigma:r_1(\sigma)\geq1}\Phi(\sigma)+\sum_{\dot0\leq\sigma:r_1(\sigma)=0}\sum_{\pi:\sigma\leq \pi}\mu(\sigma,\pi)\Psi(\pi)\\
&=\sum_{\dot0\leq\sigma:r_1(\sigma)\geq1}\Phi(\sigma)+\sum_{\dot0<\pi: r_1(\pi)=0}\sum_{\dot0<\sigma\leq\pi:r_1(\sigma)=0}\mu(\sigma,\pi)\Psi(\pi).
\end{align*}

In later subsections, we will apply this combinatoric machine to the multilinear form
\begin{align}\label{concrete mulitilinear form}\varphi: L_{p}(\mathcal M)\times\dotsm\times L_{p}(\mathcal M)\rightarrow \mathbb C\end{align}
defined by $\varphi(f_1,\dotsm,f_{p})=\tau(f^*_1f_2\dotsm f^*_{p-1}f_{p})$ for even integer $p$ or $\varphi(f_1,\dotsm,f_{p})=\tau(f_1f_2\dotsm f_{p-1}f_{p})$ for arbitrary integer $p$.

\subsection{A noncommutative upper Khintchine type inequality}\label{upper Khintchine}
Inspired by the {\it denominator orthogonality} exploited in the seminal paper \cite{IoWa05}, Pierce \cite{Pie21} introduced the notion of {\it Type $II$ $2r$-orthogonality} for $r\in \mathbb N_+$ and obtained an upper Khintchine type inequality for systems satisfying this type of orthogonality. The purpose of the present subsection is to introduce a similar notion and present the resulting Khintchine type inequality in the noncommutative setting. Recall that the 
noncommutative Khintchine inequalities \cite{Lus86, LuPi91, PiRi17} are one of the most important impetus to drive the development of noncommutative real analysis such as noncommutative Burkholder-Gundy inequalities \cite{PiXu97}, noncommutative Littlewood-Paley inequalities \cite{MePa09}, the theory of noncommutative Hardy/BMO spaces \cite{Mei07}, noncommutative maximal inequalities \cite{Pis98, Jun02, JuXu07, Mei07}, noncommutative Calder\'on-Zygmund theory \cite{Par09}, and the theory of Fourier/Shur multiplier \cite{JMP14, CGPT23, GPGR26} etc..

The first preparatory result is a noncommutative upper Khintchine type inequality for Type II $2r$-superorthogonal systems. It is related to the notion of {\it nonce} from combinatorics.
\begin{defn}[Nonces]
 Let $A_1,\dotsm, A_n$ be a collection
of sets.  A nonce of the collection $A_1,\dotsm, A_n$ is an element $s$ that belongs
to exactly one of the $A_i$. A collection of sets is {\it nonce-free} if there
does not exist {}{a nonzero element} for this collection.
\end{defn}
In \cite{Tao21}, Tao also need the combinatory concept {\it sunflower}. But at the moment of writing, we do not know how to exploit it in the present noncommutative setting.

\begin{defn}
Let $S$ be a finite set and $r\geq1$ be an  integer. A collection $(f_s)_{s\in S}\subset L_{2r}(\mathcal M)$ of noncommutative functions  indexed by elements $s\in S$ is called to be a {\it Type II $2r$-superorthogonal system} if one has 
$$\tau(f^*_{s_1}f_{s_2}\dotsm f^*_{s_{2r-1}}f_{s_{2r}})=0,$$
whenever the collection $\{s_1\}, \dotsm,  \{s_{2r}\}$ contains {}{a nonzero element}.
\end{defn}

The nomenclature {``Type II''} is due to Pierce \cite{Pie21}; a stronger notion of Type I
superorthogonality and a weaker notion of Type III superorthogonality were also
discussed in that paper. But it is worthy to point out that a notion called {\it $2r$-orthogonality} had been previously investigated by Pisier \cite{Pis00}, which is even weaker than Type III superorthogonality.

\begin{thm}\label{thm:Khintchin inequality}
Let $S$ be a finite set and $r\geq1$ be an  integer.  If $(f_s)_{s\in S}$ is a Type $II$ $2r$-superorthogonal system in $L_{2r}(\mathcal M)$, then 
\begin{align}\label{Khintchin for system}
\left\|\sum_s{f_s}\right\|_{2r}\leq O(r)\max\left\{\left\|\left(\sum_s|f_s|^2\right)^{\frac12}\right\|_{2r}, \left\|\left(\sum_s|f^*_s|^2\right)^{\frac12}\right\|_{2r}\right\}.
\end{align}
\end{thm}

In terms of the language of operator space, the right hand side of \eqref{Khintchin for system} is the canonical mixed column and row norms, which can be written as
$$\left\|\sum_{s\in S}f_s\otimes\delta_s\right\|_{RC_{2r}(\mathcal M)}.$$
Here $(\delta_s)_{s\in S}$ is the canonical basis of space $RC(\mathcal M)$.

When $\mathcal M$ is commutative which means $\mathcal M=L_\infty(\Omega)$ for some classical measure space $\Omega=(\Omega,\mu)$, the Khintchine type inequality \eqref{Khintchin for system} with an optimal order $O(\sqrt{r})$ was obtained by Tao \cite{Tao21}. Tao's argument is first to  fix  one $\omega\in\Omega$ and then to exploit  the commutativity to do numerous polynomial expansions and elementary combinatorics. It does not seem possible to get a direct noncommutative analogue. So at the moment of writing, we have no idea how to achieve the optimal order $O(\sqrt r)$ in the noncommutative setting. In the noncommutative setting, Pisier \cite{Pis00} has essentially proved  \eqref{Khintchin for system} under a weaker condition called $2r$-orthogonality condition by exploiting a sophisticated combinatoric approach, and the latter is closely related to the method in the present section. Pisier used the free Khinchine's inequality to get an order $O(r)$.
We will provide a complete proof of Theorem \ref{thm:Khintchin inequality} by using the ordinary noncommutative Khintchine's inequality. The arguments will play an instrumental role in the next two subsections. 

\begin{proof}
By a standard technique of two by two matrices, one may assume $(f_s)_{s\in S}$ to be self-adjoint. Otherwise, we will consider the self-adjoint operators
$F_s=f_s\otimes e_{1,2}+f^*_s\otimes e_{2,1}$ belonging to the  tensor algebra $\mathcal M\otimes \mathbb M_2$ equipped with the tensor trace $\tau\otimes \mathrm{tr}$ where $\mathrm{tr}$ is the canonical trace on the two-dimensional matrix algebra $\mathbb M_2$. Then it is easy to verify that 
$$\left\|\sum_s{F_s}\right\|_{L_{2r}(\mathcal M\otimes \mathbb M_2)}=2^{1/r}\left\|\sum_s{f_s}\right\|_{L_{2r}(\mathcal M)}$$
and
$$\left\|\sum_{s\in S}F_s\otimes\delta_s\right\|_{RC_{2r}(\mathcal M\otimes\mathbb M_2)}=2^{1/r}\left\|\sum_{s\in S}f_s\otimes\delta_s\right\|_{RC_{2r}(\mathcal M)}.$$

Given a self-adjoint sequence $(f_s)_{s\in S}\subset L_{2r}(\mathcal M)$, define
$$f=\sum_{s\in S}f_s,\quad S(f)=\left(\sum_{s\in S}|f_s|^2\right)^{\frac12}.$$
Now applying the specific multilinear form after \eqref{concrete mulitilinear form}, we have
\begin{align*}
\tau(f^{2r})=\Psi(\dot0)=\sum_{\dot0\leq\sigma}\Phi(\sigma),
\end{align*}
where $\Phi$ and $\Psi$ are defined as follows:
$$\Phi(\sigma)=\sum_{g:\pi(g)=\sigma}\tau(f_{g(1)}f_{g(2)}\dotsm f_{g(2r-1)}f_{g(2r)}),\;\Psi(\sigma)=\sum_{\sigma\leq\pi}\Phi(\pi).$$
Then applying the Type $II$ $2r$-superorthogonality and Proposition \ref{prop:mobius function} (i), one has
\begin{align}\label{inversion}
\tau(f^{2r})&=\sum_{\dot0\leq\sigma:r_1(\sigma)\geq1}\Phi(\sigma)+\sum_{\dot0\leq\sigma:r_1(\sigma)=0}\Phi(\sigma) \nonumber\\
&=\sum_{\dot0\leq\sigma:r_1(\sigma)=0}\Phi(\sigma)\nonumber\\
&=\sum_{\dot0\leq\sigma:r_1(\sigma)=0}\sum_{\pi:\sigma\leq \pi}\mu(\sigma,\pi)\Psi(\pi)\nonumber\\
&=\sum_{\dot0<\pi: r_1(\pi)=0}\sum_{\dot0<\sigma\leq\pi:r_1(\sigma)=0}\mu(\sigma,\pi)\Psi(\pi).
\end{align}
Thus the desired estimate \eqref{Khintchin for system} follows from Proposition \ref{prop:estimates of mobius function} and Lemma \ref{lem:Pisier's est} below,
$$\tau(f^{2r})\leq 4^{2r}(2r)!\|S(f)\|^{2r}_{2r},$$
where $K_{2r}$ is the bound of noncommutative Khintchine inequality having order $\lesssim \sqrt{r}$ (cf.\cite{Buc05}).
\end{proof}


 \begin{lem}\label{lem:Pisier's est}
 For any partition $\pi$, one has
\begin{align}\label{Pisier's est}
|\Psi(\pi)|\leq (2\|S(f)\|_{2r})^{2r-r_1(\pi)}\|f\|_{2r}^{r_1(\pi)}.
\end{align}
In particular, $|\Psi(\pi)|\leq 2^{2r}\|S(f)\|^{2r}_{2r}$ if $r_1(\pi)=0$.
\end{lem}

This estimate was established  by Pisier in \cite[Sublemma 3.2]{Pis00} 
Here we give a variation of his arguments that is inspired by the proof of Proposition 4.1 of \cite{HLRW}.

\begin{proof}
Set $p=2r$. For each block $B\in\pi$, let $(\xi_s^B)_{s\in S}$ be
independent uniform $|B|$-th roots of unity, with independence also
across blocks. For a singleton block these variables equal $1$.
Write $B(k)$ for the block containing $k$. The coefficient calculation
in \cite[(4.4)]{HLRW} gives
\begin{equation}\label{eq:roots}
 \mathbb E_\xi\prod_{k=1}^p \xi_{g(k)}^{B(k)}
 =\mathbf 1_{\{\pi\leq\pi(g)\}}.
\end{equation}
Indeed, in a block of $\pi$ of size $d$, each label's multiplicity must be
divisible by $d$ for its root-of-unity moment to survive. The
multiplicities sum to $d$, so a single label occurs throughout the whole block. It means that $g$ is constant on the blocks of $\pi$, that is exactly $\pi\leq \pi(g)$. We denote by $\pi(k)$ the block of $\pi$ containing $k$, $k_-$ is previous integer of $k$ into $\pi_(k)$ and $k_+$ the next one if they exist.

For each pair $e=(a,b)$ of consecutive positions in the increasing
enumeration of a block of $\pi$, choose an free family 
family of Haar unitaries $(\varepsilon_s^e)_{s\in S}$. Take the families independent (in tensor sense) between different blocks and also of
the roots of unity and set
\[
 X_k=\sum_{s\in S}\xi_s^{B(k)}
        Y_{k,s}f_s ,
\]
where 
$$Y_{k,s}=\left\{\begin{array}{ll}
1 & \textrm{if  $|\pi(k)|=1$}\\
\varepsilon_s^{(k,k_+)} & \textrm{if $k=\min {k(\pi)}$ }\\
\varepsilon_s^{(k_-,k)*} & \textrm{if $k=\max {k(\pi)}$ }\\
\varepsilon_s^{(k_-,k)*}\varepsilon_s^{(k,k_+)}& \textrm{otherwise}\end{array}\right..$$
 Expanding in the original order and using \eqref{eq:roots} yields
\begin{equation}\label{Psi}
 \mathbb E_{\xi,\varepsilon}\tau(X_1\cdots X_p)
 =\sum_{g:\,\pi\leq\pi(g)}\tau(f_{g(1)}\cdots f_{g(p)}) \mathbb E_\varepsilon\left(\prod_{k=1}^pY_{k,g(k)}\right)
 =\Psi(\pi).
\end{equation}
Indeed the product in the conditional expectation in $\xi$ is clearly one when $\pi(g)\geq \pi$.
The $Y_{k,s}$ have been choosen so that their product is always 1 when the indices $s$ match in any block. For fixed $k$ not in a singleton block, $X_k$ has the same distribution as $\sum_s\varepsilon_s  f_s$ where the $(\varepsilon_s)$ are free Haar unitaries.
 The noncommutative free Khintchine inequality gives ($p>2$)
\[
 \left(\mathbb E\|X_k\|_p^p\right)^{1/p}
 \leq 2\|S\|_p.
\]
Thus applying noncommutative H\"older's inequality
to the trace in \label{Psi} and then H\"older's inequality to the
expectation gives
\[
 |\Psi(\pi)|
 \leq \prod_{k=1}^p \bigl(\mathbb E\|X_k\|_p^p\bigr)^{1/p}
 \leq (2\|S\|_p)^{p-r_1(\pi)}\|f\|_p^{r_1(\pi)}.
\]


\end{proof}

\begin{rem}\label{rem:Khintchin for hypersystem}
In \cite{HoRi}, we have obtained a noncommutative analogue of Tao's Khintchine type inequality for hypersysterms, which is an important step to provide a cleaner proof of classical Ionescu-Wainger multiplier theorem. However, in the noncommutative setting, it is very unclear that there  has a similar significant application. This is related to the lack of  the sunflower bound in the present setting, see Remark \ref{rem:sunflower}
\end{rem}

\subsection{A noncommutative non-concentration inequality} The following non-concentration inequality will enable us to produce a tractable square function, on which one can exploit  the {\it numerator orthogonality }.

\begin{thm}\label{thm:non-concentration}
Let $S$ be a finite set and $r\geq2$ be an integer. Then for any $(f_s)_{s\in S}\subset L^+_r(\mathcal M)$, 
\begin{align}\label{non-concentration}
\left\|\sum_sf_s\right\|^r_r\leq O(r)^{2(r-1)}\sum_s\tau(f_s^r)+2{\mathcal Re}\left(\sum_{s_1,\dotsm, s_r: \;\mathrm{pairwise}\;\mathrm{distinct}}\tau(f_{s_1}\dotsm f_{s_r})\right).
\end{align}
\end{thm}

This is a noncommutative analogue of \cite{IoWa05}[Lemma 2.3]. 

\begin{rem}\label{rem:sunflower}
Note that in \cite[Corollary 3.2]{Tao21}, Tao obtained the sunflower bound when $\mathcal M=L_\infty(\Omega)$, which can be viewed as a high-degree version of \cite[Lemma 2.3]{IoWa05}. Together with his Khintchine type inequalities for hypersysterms \cite[Theorem 2.3 (ii)]{Tao21} and the application of {\it numerator orthogonality} \cite[Lemma 4.2 (iii)]{Tao21}, Tao gave a very clean proof of the desired upper square function inequality \cite[Theorem 4.3 (i)]{Tao21}. Unfortunately, at the moment of writing, we have no idea how to produce a sunflower bound in the noncommutative setting, since Tao 's argument is first to  fix one $\omega\in \Omega$ and then view the value $f_s(\omega)$ as the probability at the point $\{s\}$, all of which seems impossible in the our setting.
\end{rem}

\begin{proof}
It suffices to show 
\begin{align*}
\left\|\sum_sf_s\right\|^r_r\leq O(r)^{2(r-1)}\sum_s\tau(f_s^r)
\end{align*}
under the assumption 
\begin{align}\label{by contradiction}\left\|\sum_sf_s\right\|^r_r> 2{\mathcal Re}\left(\sum_{s_1,\dotsm, s_r: \;\mathrm{pairwise}\;\mathrm{distinct}}\tau(f_{s_1}\dotsm f_{s_r})\right).\end{align}
By \eqref{by contradiction}, in terms of the multilinear form \eqref{concrete mulitilinear form} and applying Proposition \ref{prop:mobius function} (i) (iii), we have
\begin{align*}
\frac{1}{2}\left\|\sum_sf_s\right\|^r_r&\leq \left\|\sum_sf_s\right\|^r_r-{\mathcal Re}\left(\sum_{s_1,\dotsm, s_r: \;\mathrm{pairwise}\;\mathrm{distinct}}\tau(f_{s_1}\dotsm f_{s_r})\right)\\
&={\mathcal Re}\left(\left\|\sum_sf_s\right\|^r_r-\sum_{s_1,\dotsm, s_r: \;\mathrm{pairwise}\;\mathrm{distinct}}\tau(f_{s_1}\dotsm f_{s_r})\right)\\
&={\mathcal Re}\left(\Psi(\dot0)-\Phi(\dot0)\right)={\mathcal Re}\left(\sum_{\dot0<\sigma}\Phi(\sigma)\right)\\
&={\mathcal Re}\left(\sum_{\dot0<\sigma}\sum_{\sigma\leq\pi}\mu(\sigma,\pi)\Psi(\pi)\right)\\
&={\mathcal Re}\left(\sum_{\dot0<\pi}\Psi(\pi)\cdot\sum_{\dot0<\sigma\leq\pi}\mu(\sigma,\pi)\right)\\
&={\mathcal Re}\left(\sum_{\dot0<\pi}\Psi(\pi)\cdot(-\mu(\dot0,\pi))\right).
\end{align*}
Then by noting that $r_1(\pi)\leq r-2$ since $\pi>\dot0$, Lemma \ref{lem:Pisier's est} yields
\begin{align*}
\frac{1}{2}\left\|\sum_sf_s\right\|^r_r\leq \sum_{u=0}^{r-2}\sum_{\pi:r_1(\pi)=u}|\mu(\dot0,\pi)|(2\|S(f)\|_{r})^{r-u}\left\|\sum_sf_s\right\|_r^{u}.
\end{align*}
By the formula for the $\mu$, one has
\begin{align*}
\sum_{\pi:r_1(\pi)=u}|\mu(\dot0,\pi)|=\sum_{\sigma\in P_{r-u}: r_1(\sigma)=0} \binom{r}u|\mu(\dot0,\sigma)|\leq \frac {r!}{u!},
\end{align*}
where we have used \eqref{estimate of mobius function 1} in the last inequality.
Therefore, 
$$\left\|\sum_sf_s\right\|^r_r\leq 2\sum_{u=0}^{r-2}(2\|S(f)\|_{r})^{r-u}\left\|\sum_sf_s\right\|_r^{u} (r-u)!.$$
Now applying Lemma \ref{lem:numerical}, we get
\begin{align*}
\left\|\sum_sf_s\right\|_r\leq 
6r\left\|\left(\sum_s|f_s|^2\right)^{\frac12}\right\|_r.
\end{align*}
Note that $f_s$'s are positive, one may apply Lemma \ref{lem:interp1} below to obtain
\begin{align*}
\left\|\left(\sum_s|f_s|^2\right)^{\frac12}\right\|_r\leq \left\|\sum_sf_s\right\|^{1-\theta}_r\left\|\left(\sum_sf^r_s\right)^{\frac1r}\right\|^{\theta}_r
\end{align*}
where $\theta$ is such that $\frac12=1-\theta+\frac{\theta} r$. Combining the above two estimates, we get the desired result,
$$\left\|\sum_sf_s\right\|^r_r\leq \Big(6r\Big)^{2(r-1)}\left\|\sum_sf_s^r\right\|_1.$$
\end{proof}

\begin{lem}\label{lem:numerical}
Let $\alpha,\beta$ be positive numbers such that
$$\alpha^r\leq 2\sum_{0\leq u<r}\alpha^r\beta^{r-u}(r-u)!\binom{r}u.$$
Then $\alpha\leq 3r\beta$.
\end{lem}

\begin{proof}
Let $t=\beta/\alpha$. One has
$$1\leq 2\sum_{0\leq u<r}t^{r-u}(r-u)!\binom{r}u.$$
By the identities 
$$\int^\infty_0s^{r-u}e^{-s}=(r-u)!,$$
we get
$$1\leq 2\int^\infty_0[(1+ts)^r-1]e^{-s}ds=2\int^\infty_0(1+ts)^re^{-s}ds-2,$$
which implies
$$\frac32\leq \int^\infty_0e^{rts-s}ds.$$

If $rt\geq 1$, then $\frac1t\leq r$ which of course gives the desired result $\alpha\leq r\beta\leq 3r\beta$. Otherwise, the above inequality provides $3/2\leq (1-rt)^{-1}$, which yields $\frac 1t\leq 3r$, the desired assertion.

\end{proof}

\begin{lem}\label{lem:interp1}
For any $p\geq2$ and any finite sequence $(f_k)_k\subset L_p^+(\mathcal M)$, one has
\begin{align}\label{interp1}
\left\|\left(\sum_kf_k^2\right)^{\frac12}\right\|_p\leq \left\|\sum_kf_k\right\|^{1-\theta}_p\left\|\left(\sum_kf^p_k\right)^{\frac1p}\right\|^{\theta}_p
\end{align}
where $\theta$ is such that $\frac12=1-\theta+\frac{\theta} p$.
\end{lem}

\begin{proof}
First, we rewrite the desired result \eqref{interp1} as
\begin{align*}
\left\|\sum_kf_k^2\right\|_{\frac p2}\leq \left\|\sum_kf_k\right\|^{2(1-\theta)}_p\left\|\sum_kf^p_k\right\|^{\frac{2\theta}p}_1.
\end{align*}
It is now an easy exercise in interpolation as $L_{(\frac p2)}(\mathcal M)=(L_{p}(\mathcal M), L_1(\mathcal M))_{\eta}$ with $\eta=\frac 1 {p-1}$. By approximation one can assume that 
$f_k$ are combination of finite projections. Then one consider the function 
$F(z)=\sum_k f_k^{1+(p-1)z}$ defined on  the closed unit strip into $L_1+L_p$. It continuous bounded and holomorphic in its interior, thus
$$\|\sum_kf_k^2\|_{\frac p2}=\|F(\eta)\|_{\frac p 2} \leq \sup_{t\in \mathbb R} \|F(it)\|_p^{1-\eta}.\sup_{t\in \mathbb R} \|F(1+it)\|_1^\eta=\|\sum_kf_k\|^{2(1-\theta)}_p\|\sum_kf^p_k\|^{\frac{2\theta}p}_1.$$
Where we used the classic consequence of the H\"older inequality that $\| \sum a_ku_k \|_q\leq \| \sum a_k \|_q$ when $a_k\geq 0$ and $u_k$ are contractions commuting with $a_k$.
\end{proof}

\subsection{A non-trivial noncommutative analogue of an obvious commutative inequality}

\begin{thm}\label{thm:01}
For any integer $r\geq2$ and any finite sequence $(f_k)_k\subset L^+_r(\mathcal M)$, one has
\begin{align}\label{01}
\left|\sum_{s_1,\dotsm, s_r: \;\mathrm{pairwise}\;\mathrm{distinct}}\tau(f_{s_1}\dotsm f_{s_r})\right|\leq O(r)^{r} \left\|\sum_sf_s\right\|^r_r.
\end{align}
\end{thm}

When $\mathcal M=L_\infty(\Omega)$, the above inequality holds trivially with constant 1 since the multiplication of non-negative numbers or functions remain non-negative. In the noncommutative setting, as recalled several times before, the product of two positive operators may be not even self-adjoint!  This really brings many substantial difficulties in developing noncommutative real analysis, in particular in the present paper. We overcome the present obstacle by using the combinatoric approach introduced above.

\begin{proof}
In terms of the combinatoric language and multilinear form \eqref{concrete mulitilinear form} introduced above, the desired estimate \eqref{01} can be interpreted as
$$|\Phi(\dot0)|\leq O(r)^{r}\Psi(\dot0).$$
Inspecting the proof of Theorem \ref{thm:non-concentration}, we have
\begin{align*}
|\Phi(\dot0)-\Psi(\dot0)|\leq \sum_{u=0}^{r-2}(2\|S(f)\|_{r})^{r-u}\left\|\sum_sf_s\right\|_r^{u} (r-u)!\binom{r}u.
 \end{align*}
Since $f_s$ are positive, one gets easily (as in Lemma \ref{lem:interp1}, this uses $r\geq 2$)
\begin{align*}
\|S(f)\|_{r}=\left\|\left(\sum_sf_s^2\right)^{\frac12}\right\|_r\leq \left\|\sum_sf_s\right\|_r.
\end{align*}
Thus
$$|\Phi(\dot0)-\Psi(\dot0)|\leq \left\|\sum_sf_s\right\|^r_r \sum_{u=0}^{r-2}2^{r-u} \frac{r!}{u!}\leq \left\|\sum_sf_s\right\|^r_r r! 2^re^{\frac 1{2}}.$$
Therefore,
$$|\Phi(\dot0)|\leq |\Phi(\dot0)-\Psi(\dot0)|+\Psi(\dot0)=O(r)^{r} \Psi(\dot0).$$

\end{proof}

\begin{rem}\label{rem:01}
At the moment of writing, we do not know any easier proof; it is not known  either that the constant can be taken to be 1.
\end{rem}

\section{ The upper square function inequalities }

This section is devoted to the proof of the upper square function inequalities that was stated in Theorem \ref{thm:square function inequalities} (i).

\begin{proof}
{\bf The cases $k\leq 1$.} The case $k=0$ is trivial. Recalling
$$\Sigma_{\leq1}=\Sigma_{\emptyset}\bigcup\bigcup_{A\in \binom{S} {  1}}\Sigma_A=\Sigma_{\{0\}}\bigcup\bigcup_{s\in S}\Sigma_{\{s\}},$$
the upper inequality of Theorem \ref{thm:square function inequalities} (i) can be reformulated as
 \begin{align}\label{square function inequalities k=1}
\nonumber&\quad\quad\left\|\sum_{s\in{S}}f_{\Sigma_{\{s\}}}\right\|^{2r}_{L_{2r}(\mathcal A)}=\left\|\sum_{s\in{S}}\sum_{\alpha\in \Sigma_{\{s\}}}f_{\alpha}\right\|^{2r}_{L_{2r}(\mathcal A)} \\
\nonumber&\leq O(r)^{4r}\left(\sum_{s\in S}\left\|\sum_{\alpha\in \Sigma_{\{s\}}}f_{\alpha}\right\|^{2r}_{L_{2r}(\mathcal A)}+\left\|\sum_{s\in{S}}\sum_{\alpha\in \Sigma_{\{s\}}}f_{\alpha}\otimes e_{\alpha,0}\right\|^{2r}_{L_{2r}(\mathcal A\overline{\otimes} B(\ell_2))}+\left\|\sum_{s\in{S}}\sum_{\alpha\in \Sigma_{\{s\}}}f_{\alpha}\otimes e_{0,\alpha}\right\|^{2r}_{L_{2r}(\mathcal A\overline{\otimes}B(\ell_2))}\right)\\
&\simeq O(r)^{4r}\max\left(\sum_{s\in S}\left\|\sum_{\alpha\in \Sigma_{\{s\}}}f_{\alpha}\right\|^{2r}_{L_{2r}(\mathcal A)}, \left\|\left(\sum_{s\in{S}}\sum_{\alpha\in \Sigma_{\{s\}}}|f_{\alpha}|^2\right)^{\frac12}\right\|^{2r}_{L_{2r}(\mathcal A)}, \left\|\left(\sum_{s\in{S}}\sum_{\alpha\in \Sigma_{\{s\}}}|f^*_{\alpha}|^2\right)^{\frac12}\right\|^{2r}_{L_{2r}(\mathcal A)}\right).
 \end{align}
 The three terms correspond to the choices $A=\{s\}$  with $B=C=\emptyset$, $A=C=\emptyset$ with $B=\{s\}$ and $A=B=\emptyset$ with $B=\{s\}$. Using the triangular inequality instead of the full matrix can be absorbed by $O(r)$.
 This is the same for the term $A=B=C=\emptyset$ that corresponds to $f_0$ that can be handled easily.
 
 The reformulation of \eqref{square function inequalities k=1} in terms of the following formula will simplify the notations a lot in showing the cases $k\geq2$ by induction:
 $$\max\left(\left\|\sum_{s\in S}\sum_{\alpha\in \Sigma_{\{s\}}}f_{\alpha}\otimes \delta_{s}\right\|^{2r}_{L_{2r}(\mathcal A\otimes \ell_\infty(S))}, \left\|\sum_{s\in{S}}\sum_{\alpha\in \Sigma_{\{s\}}}f_{\alpha}\otimes \delta_\alpha\right\|^{2r}_{L_{2r}(\mathcal A\otimes\ell^c_2(S))}, \left\|\sum_{s\in{S}}\sum_{\alpha\in \Sigma_{\{s\}}}f_{\alpha}\otimes \delta_\alpha\right\|^{2r}_{L_{2r}(\mathcal A\otimes\ell^r_2(S))}\right).$$
 
Let us establish the above inequality by three steps. Firstly, we show a Khintchine type inequality:  let $F_s=f_{\Sigma_{\{s\}}}$, and we claim that 
\begin{align}\label{s1}
\left\|\sum_{s\in S}F_s\right\|^{2r}_{L_{2r}(\mathcal A)}\leq O(r)^{2r}\max\left(\left\|\left(\sum_{s\in{S}}|F_{s}|^2\right)^{\frac12}\right\|^{2r}_{L_{2r}(\mathcal A)}, \left\|\left(\sum_{s\in{S}}|F^*_{s}|^2\right)^{\frac12}\right\|^{2r}_{L_{2r}(\mathcal A)}\right).
\end{align}
This is an application of  Theorem \ref{thm:Khintchin inequality}  once we have checked that $(F_s)_{s\in S}$ satisfies the Type $II$ $2r$-orthogonality:
$${\phi}({F}^*_{s_1}{F}_{s_2}\dotsm{F}^*_{s_{2r-1}} {F}_{s_{2r}})=0$$
for any fixed $s_1,\dotsm, s_{2r}$ containing {}{a nonzero element}.
When expanding $F_s$,  {}{we obtain sums} of the form
$$\phi(f_{\alpha_1}^*f_{\alpha_2}\dotsm f_{\alpha_{2r-1}}^*f_{\alpha_{2r}})$$
with $\alpha_i\in \Sigma_{\{s_i\}}$. We claim
$$\phi(f_{\alpha_1}^*f_{\alpha_2}\dotsm f_{\alpha_{2r-1}}^*f_{\alpha_{2r}})=0$$
 Indeed, recall that $f_\alpha$ has Fourier support in $\alpha+[-\varepsilon, \varepsilon]^d$; inspecting the Fourier transform, it suffices to prove that in $\mathbb T^d$
 $$\sum^{2r}_{i=1}(-1)^{i}(\alpha_i+\theta_i)\neq0$$
 whenever $\theta_i\in[-\varepsilon,\varepsilon]$ for $i=1,\dotsm, 2r$. As $s_1,\dotsm, s_{2r}$ contains {}{a nonzero element}, there exists a set $A\subset S$ that contains all but exactly one of $s_1,\dotsm, s_{2r}$. Recalling that $Q_A=\prod_{q\in A}q$ and that the elements of $S$ are pairewise coprime, {}{we conclude that} $Q_A\sum^{2r}_{i=1}(-1)^{i}\alpha_i$ has precisely one non-zero term in $\mathbb T^d$, and thus the point $\sum^{2r}_{i=1}(-1)^{i}\alpha_i\in \mathbb T^d$ is non-zero. On the other hand, note that the coordinates of this point consist of rational numbers of denominator at most ${q^{2r}_{\max}}$, in particular, the point differ from the original point in $\ell_\infty$ metric by at least $\frac{1}{q^{2r}_{\max}}$. Thus the claim follows from the triangle inequality and \eqref{small varepsilon}.

Secondly, we apply the noncommutative concentration inequality, Theorem \ref{thm:non-concentration}, to the first term on the right hand side of \eqref{s1}:
\begin{align}\label{s2}
\nonumber&\left\|\left(\sum_{s\in{S}}|F_{s}|^2\right)^{\frac12}\right\|^{2r}_{L_{2r}(\mathcal A)}=\left\|\sum_{s\in{S}}|F_{s}|^2\right\|^{r}_{L_{r}(\mathcal A)}\\
&\leq O(r)^{{2}(r-1)}\sum_s\phi(|F_s|^{2r})+2{\mathcal Re}\left(\sum_{s_1,\dotsm, s_r: \;\mathrm{pairwise}\;\mathrm{distinct}}\phi(|F_{s_1}|^2\dotsm |F_{s_r}|^2)\right).
\end{align}
The first term of the above formula is just the first quantity appeared in \eqref{square function inequalities k=1}, while 
the estimate of the second term is proceeded by exploiting the numerator orthogonality, that is, for pairwise distinct $s_1,\dotsm, s_r$, one has 
\begin{align}\label{numerator orth k=1}
{\phi}(|{F}_{s_1}|^2\dotsm |{F}_{s_r}|^2)={\phi}\left(\sum_{\alpha_1\in \Sigma_{\{s_1\}}}|{f}_{\alpha_1}|^2\dotsm \sum_{\alpha_r\in \Sigma_{\{s_r\}}}|{f}_{\alpha_r}|^2\right).
\end{align}
Let us justify it. When expanding the product on the left hand side of the above identity  in terms of $F_s$, {}{we obtain sums} of the form
\begin{align}\label{numerator orth k=1 2}
\phi(f_{\alpha_1}^*f_{\beta_1}\dotsm f_{\alpha_r}^*f_{\beta_r})
\end{align}
with 
$$(\alpha_1, \dotsm, \alpha_r), \;(\beta_1,\dotsm, \beta_r)\in \Sigma_{\{s_1\}}\times \dotsm\times \Sigma_{\{s_r\}}.$$ 
We claim that if $(\alpha_1, \dotsm, \alpha_r)\neq(\beta_1,\dotsm, \beta_r)$, then 
$$\phi(f_{\alpha_1}^*f_{\beta_1}\dotsm f_{\alpha_r}^*f_{\beta_r})=0.$$
By inspecting the Fourier transform, it suffices to show that in $\mathbb T^d$
$$-\sum_{i=1}^r(\alpha_i+\theta_i)+\sum_{i=1}^r(\beta_i+\theta_i)\neq0$$
 whenever $\theta_i\in[-\varepsilon,\varepsilon]^d$ for $i=1,\dotsm, 2r$. Since $s_1,\dotsm, s_r$ are pairwise coprime, by the Chinese remainder theorem, {}{it is straightforward to see that} the point $\sum_{i=1}^r(\beta_i-\alpha_i)$ is non-zero. Finally, the coordinates of this point consist of rational numbers of denominator at most $q_{\max}^{2r}$, and the claim now follows from \eqref{small varepsilon} and the triangle inequality. Thus we get \eqref{numerator orth k=1}.

Lastly, we appeal to Theorem \ref{thm:01} to get
\begin{align*}
&\left|\sum_{s_1,\dotsm, s_r: \;\mathrm{pairwise}\;\mathrm{distinct}}\phi(|F_{s_1}|^2\dotsm |F_{s_r}|^2)\right|\\
&=\left|\sum_{s_1,\dotsm, s_r: \;\mathrm{pairwise}\;\mathrm{distinct}}\phi\left(\sum_{\alpha_1\in \Sigma_{\{s_1\}}}|f_{\alpha_1}|^2\dotsm \sum_{\alpha_r\in \Sigma_{\{s_r\}}}|f_{\alpha_r}|^2\right)\right|\\
&\leq O(r)^{r} \left\|\sum_s\sum_{\alpha \in \Sigma_{\{s\}}}|f_{\alpha}|^2\right\|^r_{L_r(\mathcal A)}
\end{align*}
which is just the second quantity appeared in \eqref{square function inequalities k=1}.
Thus we get 
\begin{align*}
\left\|\left(\sum_{s\in{S}}|F_{s}|^2\right)^{\frac12}\right\|^{2r}_{L_{2r}(\mathcal A)}\leq O(r)^{2(r-1)}\max\left(\sum_{s\in S}\left\|\sum_{\alpha\in \Sigma_{\{s\}}}f_{\alpha}\right\|^{2r}_{L_{2r}(\mathcal A)}, \left\|\left(\sum_{s\in{S}}\sum_{\alpha\in \Sigma_{\{s\}}}|f_{\alpha}|^2\right)^{\frac12}\right\|^{2r}_{L_{2r}(\mathcal A)}\right),
\end{align*}
and similarly for the row case,
\begin{align*}
\left\|\left(\sum_{s\in{S}}|F^*_{s}|^2\right)^{\frac12}\right\|^{2r}_{L_{2r}(\mathcal A)}\leq O(r)^{2(r-1)}\max\left(\sum_{s\in S}\left\|\sum_{\alpha\in \Sigma_{\{s\}}}f_{\alpha}\right\|^{2r}_{L_{2r}(\mathcal A)}, \left\|\left(\sum_{s\in{S}}\sum_{\alpha\in \Sigma_{\{s\}}}|f^*_{\alpha}|^2\right)^{\frac12}\right\|^{2r}_{L_{2r}(\mathcal A)}\right),
\end{align*}
 which together yield the estimate \eqref{square function inequalities k=1} with desired order $O(r)^{4r}$.

\bigskip

{\bf The cases $k\geq 2$.} As used in \cite{Tao21}, we will exploit the probabilistic decoupling method.
Recall that $\Sigma_{\leq k}=\bigcup_{A\in \binom{S} { \leq k} }\Sigma_A$. By the triangle inequality,
\begin{align*}
\|f_{\Sigma_{\leq k}}\|_{L_{2r}(\mathcal A)}=\left\|\sum_{A\in \binom{S}{  \leq k}}{f_{\Sigma_A}}\right\|_{L_{2r}(\mathcal A)}\leq \sum_{k'\leq k}\left\|\sum_{A\in \binom{S} {  k'} }{f_{\Sigma_A}}\right\|_{L_{2r}(\mathcal A)}.
\end{align*}

Since  for any $k'\leq k$, the following contractive inequality holds
 \begin{align*}
& \sum_{A\in \binom{S}{\leq k'} }\left\|\sum_{\begin{array}{c} {B\in \binom{S\setminus A} { \leq k'-|A|}, \beta\in \Sigma_B} \\ {C\in \binom{S\setminus (A\cup B)} { \leq k'-|A|-|B|} , \gamma\in \Sigma_C} \end{array}}f_{\beta+\gamma+\Sigma_A}\otimes e_{\beta,\gamma}\right\|_{L_{2r}(\mathcal A\overline{\otimes}B(\ell_2))}\\
&\leq  \sum_{{A\in \binom{S} { \leq k}}}\left\|\sum_{\begin{array}{c} {B\in \binom{S\setminus A} { \leq k-|A|}, \beta\in \Sigma_B} \\ {C\in \binom{S\setminus (A\cup B)} { \leq k-|A|-|B|}, \gamma\in \Sigma_C} \end{array}}f_{\beta+\gamma+\Sigma_A}\otimes e_{\beta,\gamma}\right\|_{L_{2r}(\mathcal A\overline{\otimes}B(\ell_2))},
 \end{align*} 
and $\sum_{k'\leq k}O(r)^{2k'}\leq O(r)^{2k}$, it suffices to show for any $k\geq0$
 \begin{align}\label{square function inequality k}
\nonumber & \left\|\sum_{A\in \binom{S} { k}}{f_{\Sigma_A}}\right\|_{L_{2r}(\mathcal A)}\\ 
&\quad\leq O(r)^{2k} \sum_{{A\in \binom{S} { \leq k}}}\left\|\sum_{\begin{array}{c} {B\in \binom{S\setminus A} { \leq k-|A|}, \beta\in \Sigma_B} \\ {C\in \binom{S\setminus (A\cup B)} { \leq k-|A|-|B|}, \gamma\in \Sigma_C} \end{array}}f_{\beta+\gamma+\Sigma_A}\otimes e_{\beta,\gamma}\right\|_{L_{2r}(\mathcal A\overline{\otimes}B(\ell_2))}. 
 \end{align}

We exploit the probabilistic decoupling method as in \cite{Tao21}. Consider a random partition $S = \mathbf{S}_1\uplus\dotsm\uplus \mathbf{S}_k$ by setting $\mathbf{S}_i
:= \{s \in S:\; \mathbf{i}_s = i\}$, where $\{\mathbf{i}_s,\;s\in S\}$ are independent
random variables drawn uniformly at random from $\{1, \dotsm , k\}$. Some $\mathbf{S}_i$ may be empty, then summing on the condition $s_i\in \mathbf{S}_i$ means that there is no sum.

Given a set $A\in \binom{S} {k} $, it 
takes the form $A =\{s_1,\dotsm, s_k\}$ with $s_i \in \mathbf{S}_i$
for $i = 1, \dotsm , k$ with probability precisely $\frac{k!}{k^k}$; indeed
each set $\mathbf{S}_i$ must contain exactly one element of $A$, {}{this means that}
the tuple $(\mathbf{i}_s)_{s\in A}$
forms a permutation of $\{1,\dotsm, k\}$. Thus one has
\begin{align*}
\sum_{A\in \binom{S}{  k}}{f_{\Sigma_A}}=\frac{k^k}{k!}\mathbb E\sum_{s_1\in\mathbf{S}_1,\dotsm,s_k\in\mathbf{S}_k}f_{\Sigma{\{s_1,\dotsm,s_k\}}}.
\end{align*}
Therefore, by the triangle inequality
\begin{align*}
\left\|\sum_{A\in \binom{S} {  k} }{f_{\Sigma_A}}\right\|_{L_{2r}(\mathcal A)}\leq\frac{k^k}{k!}\mathbb E\left\|\sum_{s_1\in\mathbf{S}_1,\dotsm,s_k\in\mathbf{S}_k}f_{\Sigma_{\{s_1,\dotsm,s_k\}}}\right\|_{L_{2r}(\mathcal A)}.
\end{align*}
Since $\frac{k^k}{k!}\leq e^k$, {}{it suffices to show that, for any fixed} partition $S=S_1\uplus\dotsm \uplus S_k$, 
\begin{align}\label{for a partition}
\left\|\sum_{s_1\in{S}_1,\dotsm,s_k\in{S}_k}f_{\Sigma_{\{s_1,\dotsm,s_k\}}}\right\|_{L_{2r}(\mathcal A)}\leq O(r)^{2k}\sum_{{A\in \binom{S} {\leq k} }}\left\|\sum_{\begin{array}{c} {B\in \binom{S\setminus A}{ \leq k-|A|}, \beta\in \Sigma_B} \\ {C\in \binom{S\setminus (A\cup B)} { \leq k-|A|-|B|}, \gamma\in \Sigma_C} \end{array}}f_{\beta+\gamma+\Sigma_A}\otimes e_{\beta,\gamma}\right\|_{L_{2r}(\mathcal A\overline{\otimes}B(\ell_2))}.
\end{align}
Given $s_1\in S_1,\dotsm, s_k\in S_k$, by the Chinese remainder theorem, the fact that they are coprime yields that any $\alpha\in \Sigma_{\{s_1,\dotsm,s_k\}}$ admits a unique representation $\alpha=\alpha_1+\dotsm+\alpha_k$ with $\alpha_1\in \Sigma_{\{s_1\}},\dotsm,\alpha_k\in \Sigma_{\{s_k\}}.$ Thus one may rewrite
$$f_{\Sigma_{\{s_1,\dotsm,s_k\}}}=\sum_{\alpha\in \Sigma_{\{s_1,\dotsm,s_k\}}}f_\alpha=\sum_{\alpha_1\in \Sigma_{\{s_1\}},\dotsm,\alpha_k\in \Sigma_{\{s_k\}}}f_{\alpha_1+\dotsm+\alpha_k}.$$
Then the desired inequality \eqref{for a partition} will be achieved by showing
\begin{align}\label{square function inequality for a partition}
&\left\|\sum_{s_1\in{S}_1,\dotsm,s_k\in {S}_k}\sum_{\alpha_1\in \Sigma_{\{s_1\}},\dotsm,\alpha_k\in \Sigma_{\{s_k\}}}f_{\alpha_1+\dotsm+\alpha_k}\right\|_{L_{2r}(\mathcal A)}\leq O(r)^{2k} \nonumber\\
&\quad\quad\cdot\max_{X_1,\dotsm, X_k\in \{d, c, r\}}\left\|\sum_{s_1\in{S}_1,\dotsm,s_k\in {S}_k}\sum_{\alpha_1\in \Sigma_{\{s_1\}},\dotsm,\alpha_k\in \Sigma_{\{s_k\}}}f_{\alpha_1+\dotsm+\alpha_k}\otimes \delta_{(s_1,\alpha_1)}\otimes \dotsm\otimes \delta_{(s_k,\alpha_k)}\right\|_{L_p(\mathcal A\otimes \otimes_{i=1}^{k}X_i)}
\end{align}
with the abuse of notation that if $X_i=d$ then $\delta_{(s_i,\alpha_i)}=\delta_{s_i}$ the canonical basis of $\ell_\infty(S_i)\subseteq B(\ell_2(S_i))$, if $X_i=c$ then $\delta_{(s_i,\alpha_i)}=\delta_{\alpha_i}$ is the canonical basis of $\ell^c_2(\prod_{s_i\in S_i}\Sigma_{\{s_i\}})\subseteq B(\ell_2(\prod_{s_i\in S_i}\Sigma_{\{s_i\}}))$, similarly for $X_i=r$, and
\begin{align}\label{dominate mix-norm}
\nonumber &\max_{X_1,\dotsm, X_k\in \{d, c, r\}}\left\|\sum_{s_1\in{S}_1,\dotsm,s_k\in {S}_k}\sum_{\alpha_1\in \Sigma_{\{s_1\}},\dotsm,\alpha_k\in \Sigma_{\{s_k\}}}f_{\alpha_1+\dotsm+\alpha_k}\otimes \delta_{(s_1,\alpha_1)}\otimes \dotsm\otimes \delta_{(s_k,\alpha_k)}\right\|^{2r}_{L_{2r}(\mathcal A\otimes \otimes_{i=1}^{k}X_i)}\\
&\quad\quad\leq \sum_{{A\in \binom{S} {\leq k}}}\left\|\sum_{\begin{array}{c} {B\in \binom{S\setminus A}{ \leq k-|A|}, \beta\in \Sigma_B} \\ {C\in \binom{S\setminus (A\cup B)}{ \leq k-|A|-|B|}, \gamma\in \Sigma_C} \end{array}}f_{\beta+\gamma+\Sigma_A}\otimes e_{\beta,\gamma}\right\|^{2r}_{L_{2r}(\mathcal A\overline{\otimes}B(\ell_2))}.
\end{align}

Let us first justify \eqref{dominate mix-norm}. It suffices to establish the estimate for a fixed $X_1,\dotsm, X_k$. Without loss of generality, one may assume $X_1=\dotsm=X_j=d$,  $X_{j+1}=\dotsm=X_{j+\ell}=c$, and  $X_{\ell+1}=\dotsm=X_{2r}=r$. Then note that
\begin{align*}
&\left\|\sum_{s_1\in{S}_1,\dotsm,s_k\in {S}_k}\sum_{\alpha_1\in \Sigma_{\{s_1\}},\dotsm,\alpha_k\in \Sigma_{\{s_k\}}}f_{\alpha_1+\dotsm+\alpha_k}\otimes \delta_{(s_1\alpha_1)}\otimes \dotsm\otimes \delta_{(s_k,\alpha_k)}\right\|^{2r}_{L_{2r}(\mathcal A\otimes \otimes_{i=1}^{k}X_i)}\\
&=\sum_{s_1\in{S}_1,\dotsm,s_j\in {S}_j}\left\|\sum_{s_{j+1}\in{S}_{j+1},\dotsm,s_k\in {S}_k}\sum_{\alpha_{1}\in \Sigma_{\{s_{1}\}},\dotsm,\alpha_k\in \Sigma_{\{s_k\}}}f_{\alpha_1+\dotsm+\alpha_k}\otimes \delta_{\alpha_{j+1}}\otimes \dotsm\otimes \delta_{\alpha_k}\right\|^{2r}_{L_{2r}(\mathcal A\otimes \otimes_{i=j+1}^{k}X_i)}.
\end{align*}

{}{We next consider two partial isometries.} The first one is defined as
\begin{align}\label{isometry P}
P:\;\ell_2\left(\prod_{A\in \binom{S} {  \ell}}\Sigma_A\right)\rightarrow \ell_2\left(\prod_{s_{j+1}\in S_{j+1}}\Sigma_{\{s_{j+1}\}}\right)\times \dotsm \times  \ell_2\left(\prod_{s_{j+\ell}\in S_{j+\ell}}\Sigma_{\{s_{j+\ell}\}}\right)
\end{align}
 in the following way: given $B=\{a_1,\dotsm,a_\ell\}$, there is
at most one permutation $\sigma$ such that $a_{\sigma(i)}\in {S}_{j+i}$,  then for $\Sigma_B\ni \alpha=\alpha_{j+1}+\dotsm+\alpha_{j+\ell}$ with $\alpha_{j+1}\in \Sigma_{\{a_{\sigma(1)}\}},\dotsm, \alpha_{j+\ell}\in \Sigma_{\{a_{\sigma(\ell)}\}}$ we put
$P\delta_{\alpha}=\delta_{\alpha_{j+1}}\otimes\dotsm \otimes
\delta_{\alpha_{j+\ell}}$ if $\sigma$ exists and equals  0
otherwise. 
The second one 
\begin{align}\label{isometry Q}
Q:\;\ell_2\left(\prod_{A\in \binom{S} {  k-j-\ell} }\Sigma_A\right)\rightarrow \ell_2\left(\prod_{s_{j+\ell+1}\in S_{j+\ell+1}}\Sigma_{\{s_{j+\ell+1}\}}\right)\times \dotsm \times  \ell_2\left(\prod_{s_{k}\in S_{k}}\Sigma_{\{s_{k}\}}\right)
\end{align}
is similarly defined. 
Then by denoting  $A=\{s_1,\dotsm,s_j\}$, one has the identity
\begin{align*}
\sum_{s_{j+1}\in{S}_{j+1},\dotsm,s_k\in {S}_k}&\sum_{\alpha_{1}\in \Sigma_{\{s_{1}\}},\dotsm,\alpha_k\in \Sigma_{\{s_k\}}}f_{\alpha_1+\dotsm+\alpha_k}\otimes \delta_{\alpha_{j+1}}\otimes \dotsm\otimes \delta_{\alpha_k}\\
&=(Id\otimes P\otimes Q)\left(\sum_{\begin{array}{c} {B\in \binom{S\setminus A} {  \ell}, \beta\in \Sigma_B} \\ {C\in \binom{S\setminus (A\cup B)} { k-j-\ell}, \gamma\in \Sigma_C} \end{array}}f_{\beta+\gamma+\Sigma_A}\otimes e_{\beta,\gamma}\right).
\end{align*}
Therefore, {}{the homogeneity properties of column and row spaces imply}
\begin{align*}
&\left\|\sum_{s_{j+1}\in{S}_{j+1},\dotsm,s_k\in {S}_k}\sum_{\alpha_{1}\in \Sigma_{\{s_{1}\}},\dotsm,\alpha_k\in \Sigma_{\{s_k\}}}f_{\alpha_1+\dotsm+\alpha_k}\otimes \delta_{\alpha_{j+1}}\otimes \dotsm\otimes \delta_{\alpha_k}\right\|^{2r}_{L_{2r}(\mathcal A\otimes \otimes_{i=j+1}^{k}X_i)}\\
&\quad\leq \left\|\sum_{\begin{array}{c} {B\in \binom{S\setminus A} { k-j}, \beta\in \Sigma_B} \\ {C\in \binom{S\setminus (A\cup B)} {  k-j-\ell}, \gamma\in \Sigma_C} \end{array}}f_{\beta+\gamma+\Sigma_A}\otimes e_{\beta, \gamma}\right\|^{2r}_{L_{2r}(\mathcal A\overline{\otimes}B(\ell_2))}\\
&\leq \quad\left\|\sum_{\begin{array}{c} {B\in \binom{S\setminus A}{ \leq k-|A|}, \beta\in \Sigma_B} \\ {C\in \binom{S\setminus (A\cup B)} {  \leq k-|A|-|B|} , \gamma\in \Sigma_C} \end{array}}f_{\beta+\gamma+\Sigma_A}\otimes e_{\beta,\gamma}\right\|^{2r}_{L_{2r}(\mathcal A\overline{\otimes}B(\ell_2))}.
\end{align*}
This gives the desired estimate  \eqref{dominate mix-norm}  for a fixed  $X_1,\dotsm, X_k$.

To show \eqref{square function inequality for a partition}, by induction, {}{it suffices to show that, for any fixed} $(X_1,\dotsm, X_{j-1})$,
\begin{align}\label{desired for fix X}
\nonumber&\left\|\sum_{s_1\in{S}_1,\dotsm,s_k\in {S}_k}\sum_{\alpha_1\in \Sigma_{\{s_1\}},\dotsm,\alpha_k\in \Sigma_{\{s_k\}}}f_{\alpha_1+\dotsm+\alpha_k}\otimes \delta_{(s_1,\alpha_1)}\otimes \dotsm\otimes \delta_{(s_{j-1},\alpha_{j-1})}\right\|_{L_{2r}(\mathcal A\otimes \otimes_{i=1}^{j-1}X_i)}\\
&\leq O(r)^{2}\max_{X_j\in \{d, c, r\}}\left\|\sum_{s_1\in{S}_1,\dotsm,s_k\in {S}_k}\sum_{\alpha_1\in \Sigma_{\{s_1\}},\dotsm,\alpha_k\in \Sigma_{\{s_k\}}}f_{\alpha_1+\dotsm+\alpha_k}\otimes \delta_{(s_1,\alpha_1)}\otimes \dotsm\otimes \delta_{(s_j,\alpha_j)}\right\|_{L_{2r}(\mathcal A\otimes \otimes_{i=1}^{j}X_i)}.
\end{align}
But this will follow from the case $k=1$ by applying to the non commutative measure space $\bar{\mathcal A}=\mathcal A\overline{\otimes}B(\ell_2)\overline{\otimes}\dotsm \overline{\otimes}B(\ell_2)$ with tensor trace $\bar{\phi}$ which contains $\mathcal A\otimes \otimes_{i=1}^{j-1}X_i$ as a complemented subspace (see the convention made just after \eqref{square function inequality for a partition}), and the functions
$$\bar{f}_{\alpha_j}=\sum_{s_1\in{\mathbf{S}}_1,\dotsm,s_{j-1}\in\mathbf{S}_{j-1}}\sum_{\alpha_1\in \Sigma_{\{s_1\}},\dotsm,\alpha_{j-1}\in \Sigma_{\{s_{j-1}\}}}f_{\alpha_1+\dotsm+\alpha_{j-1}+\Sigma_{S_{j+1}\uplus\dotsm\uplus S_k}}\otimes \delta_{(s_1,\alpha_1)}\otimes \dotsm\otimes \delta_{(s_{j-1},\alpha_{j-1})}.$$

Let us give again the arguments by three steps in this case. Firstly, we define
$$\bar{F}_{s_j}=\bar{f}_{\Sigma_{\{s_j\}}}=\sum_{\alpha_j\in \Sigma_{\{s_j\}}}\bar{f}_{\alpha_j},$$
and show a Khintchine type inequality 
\begin{align}\label{ks1}
\left\|\sum_{s_j\in S_j}\bar{F}_{s_j}\right\|^{2r}_{L_{2r}(\bar{\mathcal A})}\leq O(r)^{2r}\max\left(\left\|\left(\sum_{s_j\in{S_j}}|\bar{F}_{s_j}|^2\right)^{\frac12}\right\|^{2r}_{L_{2r}(\bar{\mathcal A})}, \left\|\left(\sum_{s_j\in{S_j}}|\bar{F}^*_{s_j}|^2\right)^{\frac12}\right\|^{2r}_{L_{2r}(\bar{\mathcal A})}\right).
\end{align}
This is again an application of Theorem \ref{thm:Khintchin inequality} once we have  checked that $(\bar{F}_{s_j})_{s_j\in S_j}$ satisfies the Type $II$ $2r$-orthogonality in terms of {\it denominator orthogonality}: 
$$\bar{\phi}(\bar{F}^*_{s^1_j}\bar{F}_{s^2_j}\dotsm\bar{F}^*_{s^{2r-1}_j} \bar{F}_{s^{2r}_j})=0$$
for any fixed $s^1_{j},\dotsm, s^{2r}_j$ containing {}{a nonzero element}.
When expanding the product and taking the trace $\bar{\phi}$, {}{we obtain sums} of terms which have as a factor
$$\phi(f_{\alpha^1}^*f_{\alpha^2}\dotsm f_{\alpha^{2r-1}}^*f_{\alpha^{2r}})$$
with $\alpha^i\in \Sigma_{A_i}$, where the only element of $ {{A_i\in \binom{S} {\leq k}}}$ from
${S}_j$ is $s_j^i$. Hence $A_1,\dotsm, A_{2r}$ contains {}{a nonzero element}, and we claim
 $$\phi(f_{\alpha^1}^*f_{\alpha^2}\dotsm f_{\alpha^{2r-1}}^*f_{\alpha^{2r}})=0.$$
 Indeed, looking at the Fourier side, we only need to prove that in $\mathbb T^d$
 $$\sum^{2r}_{i=1}(-1)^{i}(\alpha^i+\theta_i)\neq0$$
 whenever $\theta_i\in[-\varepsilon,\varepsilon]^d$ for $i=1,\dotsm, 2r$. As $A_1,\dotsm, A_{2r}$ contains {}{a nonzero element}, there exists a set $A\subset S$ that contains all but exactly one of $A_1,\dotsm, A_{2r}$. Recalling that $Q_A=\prod_{q\in A}q$ and that the elements of $S$ are pairwise coprime, {}{we conclude that} $Q_A\sum^{2r}_{i=1}(-1)^{i}\alpha^i$ has precisely one non-zero term in $\mathbb T^d$, and thus the point $\sum^{2r}_{i=1}(-1)^{i}\alpha^i\in \mathbb T^d$ is non-zero. On the other hand, note that the coordinates of this point consist of rational numbers of denominator at most ${q^{2rk}_{max}}$. Thus the claim follows from the triangle inequality and \eqref{small varepsilon}.

Secondly, we apply the noncommutative concentration inequality, Theorem \ref{thm:non-concentration}, to the first term on the right hand side of \eqref{ks1}:
\begin{align}\label{ks2}
\nonumber&\left\|\left(\sum_{s_j\in{S_j}}|\bar{F}_{s_j}|^2\right)^{\frac12}\right\|^{2r}_{L_{2r}(\bar{\mathcal A})}=\left\|\sum_{s_j\in{S_j}}|\bar{F}_{s_j}|^2\right\|^{r}_{L_{r}(\bar{\mathcal A})}\\
&\leq O(r)^{2(r-1)}\sum_{s_j\in S_j}\bar{\phi}(|\bar{F}_{s_j}|^{2r})+2{\mathcal Re}\left(\sum_{s^1_j,\dotsm, s^r_j: \;\mathrm{pairwise}\;\mathrm{distinct}}\bar{\phi}(|\bar{F}_{s^1_j}|^2\dotsm |\bar{F}_{s^r_j}|^2)\right).
\end{align}
The first term of the above formula is just the quantity corresponding to $X_j=d$ appeared in \eqref{desired for fix X}, while 
the estimate of the second term requires the use of  the {\it numerator orthogonality}, that is, for pairwise distinct $s^1_j,\dotsm, s^r_j$, one has 
\begin{align}\label{numerator orth}
\bar{\phi}(|\bar{F}_{s^1_j}|^2\dotsm |\bar{F}_{s^r_j}|^2)=\bar{\phi}\left(\sum_{\alpha^1_j\in \Sigma_{\{s^1_j\}}}|\bar{f}_{\alpha^1_j}|^2\dotsm \sum_{\alpha^r_j\in \Sigma_{\{s^r_j\}}}|\bar{f}_{\alpha^r_j}|^2\right).
\end{align}
Let us justify it. When expanding the product on the left hand side of the above identity and taking the trace $\bar{\phi}$, {}{we obtain sums} of the form
\begin{align}\label{numerator orth 2}\phi(f_{\alpha^1_j+\alpha^1_0}^*f_{\beta^1_j+\alpha^2_0}\dotsm f_{\alpha^{r}_j+\alpha^{2r-1}_0}^*f_{\beta^{r}_j+\alpha^{2r}_0})\end{align}
with $\alpha^i_0\in \Sigma_{A_0}$, $A_0\subset S\setminus S_j$ and 
$$(\alpha^1_j, \dotsm, \alpha^{r}_j), \;(\beta^1_j,\dotsm, \beta^{r}_j)\in \Sigma_{\{s^1_j\}\times \dotsm\times \Sigma_{\{s^r_j\}}}.$$ 
We claim that if $(\alpha^1_j, \dotsm, \alpha^{r}_j)\neq(\beta^1_j,\dotsm, \beta^{r}_j)$, then 
$$\phi(f_{\alpha^1_j+\alpha^1_0}^*f_{\beta^1_j+\alpha^2_0}\dotsm f_{\alpha^{r}_j+\alpha^{2r-1}_0}^*f_{\beta^{r}_j+\alpha^{2r}_0})=0.$$
By inspecting the Fourier transform, it suffices to show that in $\mathbb T^d$
$$-\sum_{i=1}^r(\alpha_0^{2i-1}+\alpha^i_j+\theta_i)+\sum_{i=1}^r(\alpha_0^{2i}+\beta^i_j+\theta_i)\neq0$$
 whenever $\theta_i\in[-\varepsilon,\varepsilon]^d$ for $i=1,\dotsm, 2r$. Multiplying by $Q_{A_0}\leq q^{|A_0|}_{\max}$ to cancel the $\alpha^i_0$ factors, we only need to show that
 $$-\sum_{i=1}^rQ_{A_0}(\alpha^i_j+\theta_i)+\sum_{i=1}^rQ_{A_0}(\beta^i_j+\theta_i)\neq0. $$
 By the Chinese remainder theorem, {}{it is straightforward to see that} the point $Q_{A_0}\sum_{i=1}^r(\beta^i_j-\alpha^i_j)$ is non-zero. Finally, the coordinates of this point consist of rational numbers of denominator at most $q_{\max}^{2r(k-|A_0|)}$, and the claim now follows from \eqref{small varepsilon} and the triangle inequality. Therefore, {}{the only terms that contribute} in the sums in the expansion of the left hand side of \eqref{numerator orth} are the ones \eqref{numerator orth 2} but with $(\alpha^1_j, \dotsm, \alpha^{r}_j)=(\beta^1_j,\dotsm, \beta^{r}_j)$, {}{which are exactly the terms that appear} in the sums of the expansion of the right hand side of \eqref{numerator orth}. Thus we get \eqref{numerator orth}.

Lastly, we apply Theorem \ref{thm:01} to get
\begin{align*}
&\left|\sum_{s^1_j,\dotsm, s^r_j: \;\mathrm{pairwise}\;\mathrm{distinct}}\bar{\phi}(|\bar{F}_{s^1_j}|^2\dotsm |\bar{F}_{s^r_j}|^2)\right|\\
&=\left|\sum_{s^1_j,\dotsm, s^r_j: \;\mathrm{pairwise}\;\mathrm{distinct}}\bar{\phi}\left(\sum_{\alpha^1_j\in \Sigma_{\{s^1_j\}}}|\bar{f}_{\alpha^1_j}|^2\dotsm \sum_{\alpha^r_j\in \Sigma_{\{s^r_j\}}}|\bar{f}_{\alpha^r_j}|^2\right)\right|\\
&\leq O(r)^r \left\|\sum_{s_j}\sum_{\alpha_j\in \Sigma_{\{s_j\}}}|\bar{f}_{\alpha_j}|^2\right\|^r_{L_r(\bar{\mathcal A})}
\end{align*}
which corresponds to the quantity  $X_j=c$ appeared in \eqref{desired for fix X}. {}{Using a similar argument} for the row norm  on the right hand side of \eqref{ks1},  one gets the term corresponding to the quantity  $X_j=r$, and thus the desired estimate \eqref{desired for fix X} is established.
\end{proof}

\begin{rem}\label{rem:numerator orth}
This {\it equality} \eqref{numerator orth} has been essentially observed by Tao in \cite{Tao21}[Lemma 4.2 (iii)], which is extremely useful in the noncommutative setting. In the original argument \cite{IoWa05} or the slightly improved one in \cite{MSZ20} they only obtained a multi-linear Khintchine type {\it inequality} that fails in our setting since the multiplication of positive operators might not be positive.
\end{rem}


\section{A  Rubio de Francia type inequality}
In this section, we show the Rubio de Francia type inequality that is stated in Theorem \ref{thm:square function inequalities} (ii).

\begin{proof}
By interpolation, we need to show \eqref{Rubio de Francia estimate} for $p=2,\infty$. {}{We first consider the easier case} $p=2$. We first claim that the major arcs $\alpha+[\varepsilon,\varepsilon]^d$, $\alpha\in\Sigma_{\leq k}$ are disjoint; more precisely, they are at least $2\varepsilon/c$-separated in the $\ell_\infty$ metric. Indeed, from Definition \ref{def:major arc system} that the coordinates of every element of $\Sigma_{\leq k}$ are rational numbers with denominator at most $q^k_{\max}$. In particular, if $\alpha\neq\beta$, they differ in $\ell_\infty$ metric by at least $\frac{1}{q_{\max}^k}$. The claim now follows from \eqref{small varepsilon}. Now, the assertion for $p=2$ follows from the claim and Plancherel's theorem, by noting that each $T_{\varphi;\beta+\gamma+\Sigma_A}f$ has Fourier transform supported in $\beta+\gamma+\Sigma_A+[-\varepsilon,\varepsilon]^d$, and each $\delta\in \Sigma_{\leq k}$ has at most $3^k$ representations of the form $\delta=\alpha+\beta+\gamma$ with $\alpha\in \Sigma_A$, $\beta\in \Sigma_B$ and $\gamma\in \Sigma_C$ where
\begin{align}\label{abbreviation}
A\in \binom{S} { \leq k}, B\in \binom{S\setminus A} { \leq k-|A|},\;\mathrm{ and}\; C\in \binom{S\setminus (A\cup B)} { \leq k-|A|-|B|}.
\end{align}

{}{For the case $p=\infty$, by} translation invariance, it suffices to show that
\begin{align*}
\left\|\sum_{\begin{array}{c} {B\in \binom{S\setminus A} {\leq k-|A|}, \beta\in \Sigma_B} \\ {C\in \binom{S\setminus (A\cup B)} { \leq k-|A|-|B|}, \gamma\in \Sigma_C} \end{array}}T_{\varphi;\beta+\gamma+\Sigma_{A}}(f)(0)\otimes e_{\beta,\gamma}\right\|_{L_\infty(\mathcal M\overline{\otimes}B(\ell_2))}\leq O_{\varphi_0}(1)^{d}O(1)^{k}\|f\|_{L_{\infty}(\mathcal A)},
\end{align*}
for any $f\in L_\infty(\mathcal A)$ and any $A\in \binom{S} { \leq k}$ uniformly. To simplify the notation, in the following arguments, the sets $B, C$ will be assumed to satisfy \eqref{abbreviation} and  the points $\beta,\gamma$ satisfy $\beta\in\Sigma_B,\gamma\in \Sigma_C$.
 By the inclusion-exclusion formula, and conceding a factor of $2^k$, we only need to show uniformly for any $A'\subseteq A$
\begin{align*}
\left\|\sum_{\begin{array}{c} {B, \beta} \\ {C, \gamma} \end{array}}T_{\varphi;\beta+\gamma+\Sigma_{\subseteq A'}}(f)(0)\otimes e_{\beta, \gamma}\right\|_{L_\infty(\mathcal M\overline{\otimes}B(\ell_2))}\leq O_{\varphi_0}(1)^{d}\|f\|_{L_{\infty}(\mathcal A)}.
\end{align*}
Testing first over $\ell_2(L_2(\mathcal M))$ and then over its dual, {}{it suffices to show that, for any fixed} vectors $(u_{\gamma})_{\gamma}$ and $(v_{\beta})_{\beta}$ with norm 1,
\begin{align*}
\left|\sum_ {B, \beta}\sum_{C,\gamma} \tau(T_{\varphi;\beta+\gamma+\Sigma_{\subseteq A'}}(fu_{\gamma}v_{\beta})(0))\right|\leq O_{\varphi_0}(1)^{d}\|f\|_{L_{\infty}(\mathcal A)};
\end{align*}
by duality, this is equivalent to
\begin{align*}
\left\|\sum_ {B, \beta}\sum_{C,\gamma} T^*_{\varphi;\beta+\gamma+\Sigma_{\subseteq A'}}(\delta_0)u_{\gamma}v_{\beta}\right\|_{L_1({\mathcal A})}\leq O_{\varphi_0}(1)^{d}.
\end{align*}
By an elementary computation, it is easy to get
$$T^*_{\varphi;\beta+\gamma+\Sigma_{\subseteq {A'}}}(\delta_0)(n)=K(n)e^{2\pi i\beta n} e^{2\pi i\gamma n}\sum_{\alpha\in \Sigma_{\subseteq A'}}e^{2\pi i\alpha n},$$
where 
$$K(n)=\int_{[-\frac12,\frac12]^d}\varphi(\frac{\xi}{\varepsilon})e^{2\pi i\xi n}d\xi$$
and thus $|K(n)|\leq O^d_{\varphi_0}(1) {\varepsilon^d}{\prod^{d}_{i=1}}(2+|\varepsilon n_i|)^{-2}$, as well as $\sum_{\alpha\in \Sigma_{\subseteq A'}}e^{2\pi i\alpha n}=Q^d_{A'}$ if $n=0$ $(\mathrm{mod} Q_{A'})$ and $0$ otherwise.
Therefore, by the noncommutative H\"older inequality,
\begin{align*}
&\left\|\sum_ {B, \beta}\sum_{C,\gamma} T^*_{\varphi;\beta+\gamma+\Sigma_{\subseteq A'}}(\delta_0)u_{\gamma}v_{\beta}\right\|_{L_1({\mathcal A})}\\
&\leq \sum_{n\in\mathbb Z^d}Q^d_{A'}|K(nQ_{A'})|\left\|\Big(\sum_ {C, \gamma}e^{2\pi i\gamma nQ_{A'}}u_{\gamma}\Big)\Big(\sum_ {B, \beta}e^{2\pi i\beta nQ_{A'}}v_{\beta}\Big)\right\|_{L_1(\mathcal M)}\\
&\leq \sum_{n\in\mathbb Z^d}Q^d_{A'}|K(nQ_{A'})|\left\|\Big(\sum_ {C, \gamma}e^{2\pi i(\gamma Q_{A'}) n}u_{\gamma}\Big)\right\|_{L_2(\mathcal M)}\left\|\Big(\sum_ {B, \beta}e^{2\pi i(\beta Q_{A'}) n}v_{\beta}\Big)\right\|_{L_2(\mathcal M)}\\
&=\sum_{n\in\mathbb Z^d}Q^d_{A'}|K(nQ_{A'})|\|U(n)\|_{L_2(\mathcal M)}\|V(n)\|_{L_2(\mathcal M)}.
\end{align*}
Now we decompose $\mathbb Z^d$ as
$$\mathbb Z^d=\bigcup_{k\in \mathbb Z^d}I_k,\;\mathrm{with}\; I_k=\{n\in \mathbb Z^d: n\varepsilon Q_{A'}\in k+(-\frac12, \frac 12]^d\}.$$
Then we proceed the arguments as
\begin{align*}
&\sum_{n\in\mathbb Z^d}Q^d_{A'}|K(nQ_{A'})|\|U(n)\|_{L_2(\mathcal M)}\|V(n)\|_{L_2(\mathcal M)}\\
&\leq \sum_{k\in\mathbb Z^d}Q^d_{A'}\sum_{n\in I_k}|K(nQ_{A'})|\|U(n)\|_{L_2(\mathcal M)}\|V(n)\|_{L_2(\mathcal M)}\\
&\leq \sum_{k\in\mathbb Z^d}Q^d_{A'}\sup_{n\in I_k}|K(nQ_{A'})|\sum_{n\in I_k}\|U(n)\|_{L_2(\mathcal M)}\|V(n)\|_{L_2(\mathcal M)}\\
&\leq \sum_{k\in\mathbb Z^d}Q^d_{A'}\sup_{n\in I_k}|K(nQ_{A'})|\Big(\sum_{n\in I_k}\|U(n)\|^2_{L_2(\mathcal M)}\Big)^{\frac12}\Big(\sum_{n\in I_k}\|V(n)\|^2_{L_2(\mathcal M)}\Big)^{\frac12}.
\end{align*}
Now we claim that 
\begin{align}\label{rubio estimate}
\sum_{n\in I_k}\|U(n)\|^2_{L_2(\mathcal M)}, \sum_{n\in I_k}\|V(n)\|^2_{L_2(\mathcal M)}\;\lesssim {(\varepsilon Q_{A'})^{-d}}.
\end{align}
Assuming the claim, we obtain the desired estimate
\begin{align*}
\lesssim \sum_{k\in\mathbb Z^d}\sup_{n\in I_k}Q^d_{A'}|K(nQ_{A'})|(\varepsilon Q_{A'})^{-d}\leq O^d_{\varphi_0}(1)   \sum_{k\in\mathbb Z^d}Q^d_{A'}{\varepsilon^d}{\prod^{d}_{i=1}}(1+|k_i|)^{-2}(\varepsilon Q_{A'})^{-d}\leq O^d_{\varphi_0}(1).
\end{align*}

The claim \eqref{rubio estimate} will follow from the lemma below.

\begin{lem}\label{lem:delta separated}
Let $H$ be a Hilbert space and $(s_j)_{j\in \mathbb Z^d}\subset \ell_2(H)$. Let $(\alpha_j)_{j}\subset \mathbb T^d$, define $S:\mathbb Z^d\rightarrow H$ as
\begin{align}\label{sum in delta}
S(n)=\sum_js_je^{2\pi i\alpha_j.n}. 
\end{align}
If $(\alpha_j)_j$ is a $\delta$-separated set for a given $0<\delta<1$, then for any cube $I$ of side-length $1/\delta$, one has
\begin{align}\label{delta separated}
\frac{1}{|I|}\sum_{n\in I}\|S(n)\|_H^2\lesssim \sum_j\|s_j\|^2_H. 
\end{align}
\end{lem}

If $(\alpha_j)_j$ is uniformly distributed on $\mathbb T^d$, then the desired estimate follows just from the Parseval identity associated to a finite group of dimension $d$. On the other hand, this should be compared to the estimate \cite[(5.1)]{Rub85} exploited by Rubio de Francia in establishing his celebrated square function inequalities. A scalar-valued one dimensional case has been established in \cite[Lemma 5.13]{Pie21}.

\begin{proof}
We first produce a weight  $w$ in the summation on the left hand side of \eqref{delta separated}. Let $\Phi\in C^\infty(\mathbb R)$ be supported in $|x|<1/4$ with $\int\Phi>1$. Then let $\Phi^*(x)=\bar{\Phi}(-x)$ and define $\phi_0=\Phi\ast\Phi^*$. Now let $w_0=\hat{\phi}_0. $ Thus $w_0(0)=|\hat{\Phi}(0)|^2>1$. Finally, we define $w(x)=\prod^{d}_{i=1}w_0(x_i)$, and it is easy to verify that $w(x)\geq0$ for all $x\in\mathbb R^d$, $w(x)\geq1$ for $|x|\leq c$ for some $c>0$. The Poisson formula gives for $x\in [-1,1]^d$
\begin{align}\label{w phi}
\sum_{n\in\mathbb Z^d}w(n\delta)e^{2\pi inx}=\sum_{n\in\mathbb Z^d}\delta^{-d}\phi(\delta^{-1}(x+n))=\delta^{-d}\phi(\delta^{-1}x),
\end{align}
where $\phi(x)=\prod^d_{i=1}\phi_0(x_i)$.

We turn to the proof of \eqref{delta separated}. We only need to show the case in which the interval $I$ is taken to be $\{n\in\mathbb Z^d:\;|n|\leq c/\delta\}$ with $c$ as above. This is because that once we have established the result \eqref{delta separated} for such an interval $I$, then it automatically holds for every translate $I+m$, since the coefficients $s_j$ are then simply replaced by $s_je^{2\pi i\alpha_j.m}$, which preserves the $\ell_2(H)$ norm; moreover, any interval of length $1/\delta$ is covered by at  most a bounded number of such translates (depending only on $c$). By considering this special case, we observe that
\begin{align*}
\frac{1}{|I|}\sum_{n\in I}\|S(n)\|_H^2&\leq \frac{1}{|I|}\sum_{n\in\mathbb Z^d}\|S(n)\|_H^2w(n\delta)\\
&=2^d\delta^d/c^d\sum_{n\in\mathbb Z^d}\sum_{j',j}\langle s_{j'},s_j\rangle_{H}^2e^{2\pi i(\alpha_{j}-\alpha_{j'}).n}w(n\delta)\\
&=2^d\delta^d/c^d\sum_{j',j}\langle s_{j'},s_j\rangle_{H}^2\delta^{-d}\phi(\delta^{-1}(\alpha_{j}-\alpha_{j'}))\\
&=2^d/c^{d}\sum_{j}\|s_j\|_H^2\phi(0),
\end{align*}
where in the second to last equation we have applied \eqref{w phi} to $x=\alpha_{j}-\alpha_{j'}$ and in the last equation we have used $\phi(\delta^{-1}(\alpha_j-\alpha_{j'}))=0$ for all $j\neq j'$ by the assumption that the set $(\alpha_j)_j$ is $\delta$-separated.
\end{proof}

Now to conclude the claim \eqref{rubio estimate}, by Lemma \ref{lem:delta separated}, it suffices to note that the points $\beta \in \Sigma_B:\; { B\in \binom{S\setminus A} { \leq k-|A|}}$ are $\varepsilon$-separated, and thus the points $\{\beta Q_{A'}\}$ are $\varepsilon Q_{A'}$-separated; a similar assertion holds for $V(n)$.

This concludes the arguments for the case $p=\infty$.

\end{proof}

\section{End of  the proof of Theorem \ref{thm:square function inequalities} and Theorem \ref{thm:nc Ionescu-Wainger sampling}}
We are now able to finish the proof of Theorems \ref{thm:square function inequalities} and \ref{thm:nc Ionescu-Wainger sampling}. The arguments are similar to those in \cite{Tao21}, and we give the details here for the completeness.

\subsection{Proof of the lower square function inequality in Theorem \ref{thm:square function inequalities} (i)}\label{proof of lower square function}
Given a major arc parameter set  $(d,k, S,\varepsilon)$  which is $(r,c)$-good for some integer $r\geq1$ and $0<c<1$. Let $
c' := \frac{1+c}{2}$ so that $c<c'<1.$
Choose a cutoff $\varphi\in C_c^\infty(\mathbb R^d)$ of product form
\begin{align}\label{phi}
\varphi(\xi_1,\dots,\xi_d)=\prod_{j=1}^d \varphi_0(\xi_j/\varepsilon),
\end{align}
where $\varphi_0\in C_c^\infty(\mathbb R)$ is a fixed real-valued even bump
function supported on
$[-c'/c,c'/c]$
and satisfying
$\varphi_0 \equiv 1
\;\text{on}\;[-1,1].$
Define $\varepsilon'=\frac{c'}{c}\varepsilon$.
As claimed at the beginning of proof of  part (ii), the rational points in $\Sigma_{\leq k}$  are at least $2\varepsilon/c=2\varepsilon'/c'$-separated in the $\ell_\infty$ metric.
Thus one has
\[
f_{\beta+\gamma+\Sigma_{A}}
=
T_{\varphi;\,\beta+\gamma+\Sigma_{A}}
f_{\Sigma_{\leq k}}.
\]
Then applying part (ii) with respect to the major arc parameter set  $(d,k, S,\varepsilon')$ that is $(r,c')$-good, one gets the desired estimate by letting $p=2r$.

\subsection{Proof of Theorem \ref{thm:nc Ionescu-Wainger sampling}} \label{proof Theorem 1.2}
We need the following sampling result, which was first explored implicitly in \cite{Bou881} and then formulated by in \cite{MSW02}.
\begin{lem}\label{lem:MSW}
Let $d \geq 1$ be an integer, let
$1 \leq p \leq \infty$, and let $X$ be a
Banach space. If $Q \geq 1$ is an integer,
and $m \in C_c^\infty(\mathbb{R}^d)$ is supported in
$\left[-\frac{1}{2Q}, \frac{1}{2Q}\right]^d,$ then
\[\|T_{m;\mathbb{T}^d[Q]}\|_{B(\ell^p(\mathbb{Z}^d;X))}\leq O(1)^d\|T_m\|_{B(L^p(\mathbb{R}^d;X))}.\]
\end{lem}

Let $(\mathcal M,\tau)$ be a noncommutative measure space. Let $m\in C_c^\infty(\mathbb R^d)$ be supported on $[-\varepsilon,\varepsilon]^d$ with Fourier multiplier $T_m$ being completely bounded on $L_{2r}(\mathbb R^d)$, and $f$ be $S_\mathcal M$-valued finitely supported function on $\mathbb Z^d$. We normalize
\[
\|T_{m}\|_{CB(L_{2r}(\mathbb R^d))}= 1, \qquad 
\|f\|_{L_{2r}(\mathcal{A})} = 1.
\]
We aim to show that
\[ \|{T}_{m;\Sigma_{\leq k}} f\|_{L_{2r}(\mathcal A)} \leq O_c(1)^d \, O(r)^{2k}.\]
Applying Theorem \ref{thm:square function inequalities} (i) to the major arc system \(({T}_{m;\alpha} f)_{\alpha \in \Sigma_{\leq k}}\), we only need to prove
\begin{align}\label{aim0}
\left(\sum_{A\in \binom{S}{\leq k}}\left\|\sum_{\begin{array}{c} {B\in \binom{S\setminus A}{\leq k-|A|}, \beta\in \Sigma_B} \\ {C\in \binom{S\setminus (A\cup B)} { \leq k-|A|-|B|}, \gamma\in \Sigma_C} \end{array}}T_{m;{\beta+\gamma+\Sigma_A}}f\otimes e_{\beta, \gamma}\right\|^{2r}_{L_{2r}(\mathcal A\overline{\otimes}B(\ell_2))} \right)^{1/(2r)}
\leq O_c(1)^{d+k}. 
\end{align}
Let \(\varphi\) be as in \eqref{phi}, we similarly  factor
\[
\mathrm{T}_{m;\beta +\gamma+ \Sigma_{A}} f = 
\mathrm{T}_{m;\beta +\gamma+ \Sigma_{\subseteq A}} \mathrm{T}_{\varphi; \beta+\gamma+ \Sigma_{A}} f.
\]
Let $\mathcal N=\mathcal M\overline{\otimes}{B(\ell_2)}$. By the sampling principle --- Lemma~\ref{lem:MSW}, we have
\[
\|\mathrm{T}_{m;\Sigma_{\subseteq A}} F\|_{\ell_{2r}(\mathbb{Z}^d; L_{2r}(\mathcal N))} \leq O(1)^d \|F\|_{\ell_{2r}(\mathbb{Z}^d; L_{2r}(\mathcal N))},
\]
for any 
\[F=\sum_{\begin{array}{c} {B\in \binom{S\setminus A}{\leq k-|A|}, \beta\in \Sigma_B} \\ {C\in \binom{S\setminus (A\cup B)} { \leq k-|A|-|B|}, \gamma\in \Sigma_C} \end{array}} F_{\beta,\gamma}\otimes e_{\beta, \gamma}.\]
Then one has $T_{m;{\beta+\gamma+\Sigma_{\subseteq A}}}=U_\beta^*U_\gamma T_{m;{\Sigma_{\subseteq A}}}U_\beta U_\gamma$ where $U_v$ is the multiplication by the unitary $n\mapsto e^{2i\pi v.n}$ of $\ell_\infty(\mathbb Z^d)$. Since
$\| \sum_{\beta,\gamma} X_{\beta,\gamma} \otimes e_{\beta,\gamma}\|_{2r}=\|\sum_{\beta,\gamma} U_\gamma U_\beta X_{\beta,\gamma} \otimes e_{\beta,\gamma}\|_{2r}$, we get
\begin{align*}
 &\left\|\sum_{\begin{array}{c} {B\in \binom{S\setminus A}{\leq k-|A|}, \beta\in \Sigma_B} \\ {C\in \binom{S\setminus (A\cup B)} { \leq k-|A|-|B|}, \gamma\in \Sigma_C} \end{array}}T_{m;{\beta+\gamma+\Sigma_{\subseteq A}}}F_{\beta,\gamma}\otimes e_{\beta, \gamma}\right\|_{L_{2r}(\mathcal A\overline{\otimes}B(\ell_2))}\\
&\quad\leq O(1)^d\left\|\sum_{\begin{array}{c} {B\in \binom{S\setminus A}{\leq k-|A|}, \beta\in \Sigma_B} \\ {C\in \binom{S\setminus (A\cup B)} { \leq k-|A|-|B|}, \gamma\in \Sigma_C} \end{array}}F_{\beta,\gamma}\otimes e_{\beta, \gamma}\right\|_{L_{2r}(\mathcal A\overline{\otimes}B(\ell_2))}.
\end{align*}
Setting $F_{\beta,\gamma}=\mathrm{T}_{\varphi; \beta+\gamma+ \Sigma_{A}} f$, then the left-hand side of \eqref{aim0} is dominated by
\[
O(1)^d \left(\sum_{A\in \binom{S}{\leq k}}\left\|\sum_{\begin{array}{c} {B\in \binom{S\setminus A}{\leq k-|A|}, \beta\in \Sigma_B} \\ {C\in \binom{S\setminus (A\cup B)} { \leq k-|A|-|B|}, \gamma\in \Sigma_C} \end{array}}T_{\varphi;{\beta+\gamma+\Sigma_{A}}}f\otimes e_{\beta, \gamma}\right\|_{L_{2r}(\mathcal A\overline{\otimes}B(\ell_2))}\\  \right)^{1/(2r)}
\]
Finally, applying the Rubio de Francia type inequalities---Theorem \ref{thm:square function inequalities} (ii) to the major arc parameter set  $(d,k, S,\varepsilon')$ that is $(r,c')$-good, the above quantity is \(\leq O_c(1)^d O(1)^k\), ending the proof of Theorem~ \ref{thm:nc Ionescu-Wainger sampling}.

\section{Failure of the signed Ionescu--Wainger multiplier estimate}

The signed estimate in \cite[Theorem~1.4]{Tao21} asserts that, for
any finite-dimensional Hilbert space $H$,
\begin{equation}\label{eq:hilbert-iw}
 \left\|\sum_{A\in\binom{S}{\leq k}}\varepsilon_A T_{m;\Sigma_A}
 \right\|_{B(\ell_{2r}(\mathbb Z^d;H))}
 \lesssim_{c,d,k,r}
 \|T_m\|_{B(L_{2r}(\mathbb R^d))},
\end{equation}
provided $r\geq1$ is an integer, $0<c<1$, $|\varepsilon_A|\leq1$,
$\operatorname{supp}m\subseteq[-\varepsilon,\varepsilon]^d$, and
$(d,k,S,\varepsilon)$ is $(r,c)$-good, i.e.,
\begin{equation}\label{eq:goodness}
 \varepsilon<\frac{c}{2r q_{\max}^{2rk}},
 \qquad q_{\max}=\max S.
\end{equation}
The following proposition shows that the Hilbert space in
\eqref{eq:hilbert-iw} cannot be replaced by a general noncommutative
$L_{2r}$-space, even if the scalar multiplier norm on the right-hand
side is replaced by its noncommutative counterpart. We do it for $d=1$ only.

\begin{prop}\label{prop:signed-iw-counterexample}
Fix integers $k\geq2$, $r\geq2$, and a constant $0<c<1$.
For every $N=2^\ell$, $\ell\geq1$, there exist a set $S$ consisting
of $2N$ distinct primes, a positive number $\varepsilon$ satisfying
\eqref{eq:goodness}, a symbol $m\in C_c^\infty(\mathbb R)$ supported
in $[-\varepsilon,\varepsilon]$, and signs
$(\varepsilon_A)_{A\in\binom{S}{\leq k}}\subseteq\{-1,1\}$ such that
\begin{equation}\label{eq:discrete-lower-bound}
 \left\|\sum_{A\in\binom{S}{\leq k}}\varepsilon_A T_{m;\Sigma_A}
 \right\|_{B(\ell_{2r}(\mathbb Z^d;S_{2r}^N))}
 \geq N^{\frac12-\frac1{2r}},
\end{equation}
where $S_p^N=L_p(M_N(\mathbb C),\operatorname{Tr})$ is the Schatten
class. On the other hand, $T_m$ is uniformly completed bounded on all $L_p$ for $1\leq p\leq infty$ independently of $N$ and $\epsilon$.
In particular, there is no analogue of \eqref{eq:hilbert-iw} with
$H$ replaced by $L_{2r}(\mathcal M)$ and a constant independent of
$S$, $\varepsilon$, $m$, the signs, and the semifinite von Neumann
algebra $(\mathcal M,\tau)$.
\end{prop}

\begin{proof}
Choose $2N$ distinct primes $p_1,\dots,p_N,q_1,\dots,q_N$, with $N$ a power of 2 and set
\[
 S=\{p_1,\dots,p_N,q_1,\dots,q_N\},\qquad
 A_{ij}=\{p_i,q_j\},\qquad 1\leq i,j\leq N.
\]
Put
\[
 \alpha_{ij}=\frac1{p_i}+\frac1{q_j}
             \pmod{\mathbb Z}.
\]
Thus $\alpha_{ij}$ has order $p_iq_j$ in $\mathbb T$,
so that $\alpha_{ij}\in\Sigma_{A_{ij}}$. Moreover, since the elements
of $S$ are distinct primes, the sets $\Sigma_A$, $A\subseteq S$,
are pairwise disjoint, and the sets $A_{ij}$ are also all distinct.

Every point in $\Sigma_{\leq k}$ has a denominator at most
$q_{\max}^k$. Consequently, two distinct points of $\Sigma_{\leq k}$
have distance at least $q_{\max}^{-2k}$ in the torus metric induced
by the sup norm. Choose
\[
 0<\varepsilon<\min\left\{\frac{c}{2r q_{\max}^{2rk}},
                         \frac1{2q_{\max}^{2k}}\right\}.
\]
Then \eqref{eq:goodness} holds and the sets
$\alpha+[-\varepsilon,\varepsilon]$, $\alpha\in\Sigma_{\leq k}$,
are pairwise disjoint.

Fix a function $\phi\in C_c^\infty(\mathbb R)$ such that
$0\leq\phi\leq1$, $\operatorname{supp}\phi\subseteq[-1,1]$,
and $\phi=1$ on $[-1/2,1/2]$. Define
\[
 m(\xi)=\phi(\xi/\varepsilon),\qquad \xi\in\mathbb R^d.
\]
By the basic well known fact,
\[
 \|T_m\|_{CB(L_p(\mathbb R)}
 \leq \|\mathcal F_{\mathbb R}^{-1}m\|_{L_1(\mathbb R)}
 =\|\mathcal F_{\mathbb R}^{-1}\phi\|_{L_1(\mathbb R)}.\]
This proves the uniform complete bound.

Take a nonzero rapidly decreasing scalar sequence $g$ on $\mathbb Z$
whose Fourier transform is supported in $(-\varepsilon/2,\varepsilon/2)$ in $\mathbb T$. Set
\[
 g_{ij}(n)=g(n)e^{-2i\pi n\alpha_{ij}},\qquad n\in\mathbb Z.
\]
Since $\widehat g_{ij}(\xi)=\widehat g(\xi-\alpha_{ij})$, the disjointness
of the major arcs and the identity $m=1$ on
$[-\varepsilon/2,\varepsilon/2]$ give
\begin{equation}\label{eq:exact-localization}
 T_{m;\Sigma_A}g_{ij}=\begin{cases}
 g_{ij},& A=A_{ij},\\
 0,& A\ne A_{ij},
 \end{cases}
 \qquad A\in\binom{S}{\leq k}.
\end{equation}

Let $H_N=(h_{ij})_{i,j=1}^N$ be a real Hadamard matrix of order $N$,
so that $h_{ij}\in\{-1,1\}$ and $H_NH_N^*=N1_N$. Such a matrix exists
because $N$ is a power of two. Let $(e_{ij})_{i,j=1}^N$ be the canonical
matrix units of $M_N(\mathbb C)$, and define
\[
 f(n)=\sum_{i,j=1}^N h_{ij}g_{ij}(n)e_{ij}.
\]
For $n\in\mathbb Z$, put
\begin{align*}
 U(n)=\operatorname{diag}\big(e^{-2i\pi n/p_1},\dots,e^{-2i\pi n/p_N}\big),\qquad
 V(n)=\operatorname{diag}\big(e^{-2i\pi n/q_1},\dots,e^{-2i\pi n/q_N}\big).
\end{align*}
These are unitary matrices, and $f(n)=g(n)U(n)H_NV(n)$. By the
unitary invariance of Schatten norms and the fact that all singular
values of $H_N$ are $\sqrt N$, we obtain, with $p=2r$,
\begin{equation}\label{eq:input-norm}
 \|f\|_{\ell_p(\mathbb Z;S_p^N)}
 =\|g\|_{\ell_p(\mathbb Z)}\|H_N\|_{S_p^N}
 =N^{\frac12+\frac1p}\|g\|_{\ell_p(\mathbb Z)}.
\end{equation}

Choose $\varepsilon_{A_{ij}}=h_{ij}$ for all $1\leq i,j\leq N$ and
$\varepsilon_A=1$ for all other $A\in\binom{S}{\leq k}$. Write
$\mathcal T=\sum_{A\in\binom{S}{\leq k}}\varepsilon_A T_{m;\Sigma_A}$.
Applying \eqref{eq:exact-localization} entrywise yields
\begin{align*}
 \mathcal T f(n)
 &=\sum_{i,j=1}^N h_{ij}^2 g_{ij}(n)e_{ij}\\
 &=g(n)U(n)J_NV(n),
\end{align*}
where $J_N=\sum_{i,j=1}^N e_{ij}$ is the all-ones matrix. The matrix
$J_N$ has rank one, with its unique nonzero singular value equal to
$N$. Therefore,
\begin{equation}\label{eq:output-norm}
 \|\mathcal T f\|_{\ell_p(\mathbb Z;S_p^N)}
 =N\|g\|_{\ell_p(\mathbb Z)}.
\end{equation}
Combining \eqref{eq:input-norm} and \eqref{eq:output-norm}, we find
\[
 \frac{\|\mathcal T f\|_{\ell_{2r}(\mathbb Z;S_{2r}^N)}}
      {\|f\|_{\ell_{2r}(\mathbb Z;S_{2r}^N)}}
 =N^{\frac12-\frac1{2r}},
\]
which proves \eqref{eq:discrete-lower-bound}. Since $r>1$, this
quantity tends to infinity as $N$ tends to infinity through powers
of two. 
\end{proof}

\begin{rem}\label{rem:schur}
The mechanism of the preceding counterexample is an embedding of
Schur multipliers into the signed major arc multipliers. Indeed, for
any sign matrix $D=(d_{ij})_{i,j=1}^N$, choose
$\varepsilon_{A_{ij}}=d_{ij}$ and take the other signs equal to one.
Writing $\mathcal T_D$ for the resulting signed multiplier and
$M_D(X)=(d_{ij}x_{ij})_{i,j=1}^N$ for the Schur multiplier on
$X=(x_{ij})_{i,j=1}^N$, we have
\[
 \mathcal T_D\big(g(\cdot)U(\cdot)XV(\cdot)\big)
 =g(\cdot)U(\cdot)M_D(X)V(\cdot).
\]
Since $X\mapsto g(\cdot)U(\cdot)XV(\cdot)$ is an isometry up to the
factor $\|g\|_{\ell_p(\mathbb Z)}$, it follows that
\[
 \|\mathcal T_D\|_{B(\ell_p(\mathbb Z;S_p^N))}
 \geq\|M_D\|_{B(S_p^N)},\qquad 1\leq p\leq\infty.
\]
In particular, the same construction gives the lower bound
$N^{|1/2-1/p|}$ for every $1\leq p\leq\infty$, because the canonical basis of $p$-Schatten class is not unconditional.
For each fixed $p$, the major arc width can be chosen to satisfy the
goodness condition for any prescribed integer $r\geq1$.
\end{rem}


\subsection*{Acknowledgments} 
The main part of this work was carried out during the first author’s visit
to the University of Caen in 2025, supported by a poste rouge from the CNRS. The first
author would like to thank \'Eric Ricard and the Department of Mathematics for their 
warm hospitality. 

The authors were also grateful to Mikael de la Salle for suggesting the introduction of 
the two partial isometries $P, Q$ defined in \eqref{isometry P} and \eqref{isometry Q}, when the first author visited him at the Institut Camille Jordan in Lyon on November 2025.

The first author
was partially supported by the National Natural Science
Foundation of China (grant nos.~12325105,
W2441002, and W2611005)

\end{document}